\documentclass[11pt,a4paper,twoside]{article}
\usepackage{geometry}
\usepackage[USenglish]{babel}
\usepackage[T1]{fontenc}
\usepackage{lmodern}
\usepackage{amsmath,amssymb,amsthm}

\usepackage{xcolor}
\usepackage[size=footnotesize,color=orange!30!white]{todonotes}
\usepackage{cite}
\usepackage{tikz}
\usetikzlibrary{backgrounds, calc}
\usepackage{thmtools,thm-restate}
\usepackage[most]{tcolorbox}
\usepackage{xspace}
\usepackage[ruled,linesnumbered]{algorithm2e}
\SetKw{Continue}{continue}
\usepackage{etoolbox}
\usepackage{fancyhdr}
\usepackage[defaultlines=3,all]{nowidow}
\usepackage{microtype}
\usepackage{hyperref}
\usepackage[nameinlink,capitalise,noabbrev]{cleveref}
\hypersetup{pdftitle={The structure of Gem-induced-minor-free graphs},
  pdfauthor={Clément Dallard and Cindy Schnyder},
  colorlinks=true,
  citecolor=green!40!black,
  linkcolor=red!40!black,
  urlcolor=blue!40!black,
  filecolor=cyan!40!black
}

\makeatletter
\AtBeginDocument{\renewcommand{\nllabel}[1]{\cref@old@label{#1}\@bsphack
    \edef\@tempa{{page}{\the\c@page}}\setcounter{page}{1}\edef\@tempb{\thepage}\expandafter\setcounter\@tempa
\cref@constructprefix{page}{\cref@pageprefix}\cref@constructprefix{AlgoLine}{\cref@lineprefix}\@ifundefined{cref@AlgoLine@alias}{\def\cref@linetype{AlgoLine}}{\edef\cref@linetype{\csname cref@AlgoLine@alias\endcsname}}\protected@edef\cref@linelabel{[\cref@linetype][\arabic{AlgoLine}][\cref@lineprefix]\csname p@AlgoLine\endcsname\csname theAlgoLine\endcsname}\protected@write\@auxout{}{\string\newlabel{#1@cref}{{\cref@linelabel}{[\@tempb][\arabic{page}][\cref@pageprefix]\thepage}{}{}{}}}\@esphack
  }}
\makeatother

\newtheorem{theorem}{Theorem}[section]
\newtheorem{lemma}[theorem]{Lemma}
\newtheorem{corollary}[theorem]{Corollary}
\newtheorem{observation}[theorem]{Observation}
\newtheorem{claim}{Claim}[theorem]

\theoremstyle{definition}
\newtheorem{definition}[theorem]{Definition}

\newenvironment{claimproof}{\proof[Proof of claim]}{\endproof}

\newcounter{casecounter}
\newcounter{caseanchorcounter}
\renewcommand{\thecasecounter}{\arabic{casecounter}}

\newcounter{subcasecounter}[casecounter]
\newcounter{subcaseanchorcounter}
\renewcommand{\thesubcasecounter}{\thecasecounter.\arabic{subcasecounter}}

\newcounter{subsubcasecounter}[subcasecounter]
\newcounter{subsubcaseanchorcounter}
\renewcommand{\thesubsubcasecounter}{\thesubcasecounter.\arabic{subsubcasecounter}}

\AtBeginEnvironment{proof}{\setcounter{casecounter}{0}\setcounter{subcasecounter}{0}\setcounter{subsubcasecounter}{0}}

\crefalias{AlgoLine}{line}\crefname{case}{Case}{Cases}
\crefname{subcase}{Case}{Cases}
\crefname{subsubcase}{Case}{Cases}
\crefname{section}{Section}{Sections}
\crefname{subsection}{Section}{Sections}
\crefname{subsubsection}{Section}{Sections}
\crefname{observation}{Observation}{Observations}
\crefname{claim}{Claim}{Claims}
\newcommand{\Gem}{\text{Gem}\xspace}
\newcommand{\NP}{\textsf{NP}\xspace}

\title{The structure of Gem-induced-minor-free graphs\thanks{An extended abstract of this paper appears in the proceedings of
  ISAAC 2026~\cite{dallard2026gem}.}}

\author{Clément Dallard\thanks{Department of Informatics, University of Fribourg,
  Switzerland. \href{mailto:clement.dallard@unifr.ch}{clement.dallard@unifr.ch}.
ORCID: \href{https://orcid.org/0000-0002-9522-3770}{0000-0002-9522-3770}.}
  \and
  Cindy Schnyder\thanks{Aix Marseille Université, CNRS, LIS, Marseille, France.
  \href{mailto:cindy.schnyder@lis-lab.fr}{cindy.schnyder@lis-lab.fr}.
  ORCID: \href{https://orcid.org/0009-0003-3424-9162}{0009-0003-3424-9162}.}
}
\date{}

\newcommand{\shorttitle}{The structure of Gem-induced-minor-free graphs}
\newcommand{\shortauthors}{C.~Dallard and C.~Schnyder}
\begin{document}

\maketitle

\begin{abstract}
  The \Gem is the graph obtained from an induced path on four vertices by adding a vertex adjacent to all vertices of the path.
  We study graphs excluding the \Gem as an induced minor.
  This class is a natural boundary case in the theory of induced minors: it appears in the known classifications for well-quasi-ordering, bounded clique-width, and the complexity of Graph Isomorphism on $H$-induced-minor-free graphs.
  We give a complete structural characterization of this class.
  Our characterization reduces the general case to the blocks of the graph and shows that every $2$-connected, \Gem-induced-minor-free graph is a cograph, is isomorphic to the $6$-vertex prism, or admits a $2$-separator whose components are either cograph components complete to the separator or path-like components.
  In particular, every $3$-connected, \Gem-induced-minor-free graph other than the Prism is a cograph.
  As an algorithmic consequence, we obtain a practical linear-time recognition algorithm for \Gem-induced-minor-free graphs.
  Finally, we prove that \Gem-induced-minor-free graphs have clique-width at most $5$ and that this bound is tight.

\end{abstract}

\section{Introduction}

In this paper, we study the class of graphs that exclude the \Gem as an induced minor.
The \Gem is obtained from the path on four vertices by adding one vertex adjacent to all vertices of the path.
The induced minor relation is the containment relation that allows vertex deletions and edge contractions; equivalently, a graph $H$ is an induced minor of a graph $G$ if $H$ can be obtained from $G$ by repeatedly deleting vertices and contracting edges.

\paragraph*{Related work on $H$-induced-minor-free graphs.}

The induced minor relation has recently received substantial attention, both from a structural and an algorithmic perspective.
It is a natural refinement of the minor relation for hereditary graph classes: contractions are allowed, but the induced nature of the remaining graph is preserved.
This makes induced minors well suited to the study of dense graph classes, where ordinary minor exclusion is often too restrictive to capture the relevant structure.

A central theme in this line of work is that excluding an induced minor imposes global structure.
Korhonen and Lokshtanov proved that every $H$-induced-minor-free graph with $m$ edges admits a balanced vertex separator of size $\mathcal{O}_H(\sqrt{m})$~\cite{korhonen2022induced}.
They gave a randomized polynomial-time algorithm to find such a separator and used their results to obtain subexponential-time algorithms for several \NP-hard problems on $H$-induced-minor-free graphs.
While this result is very general, as it does not constrain the forbidden induced minor $H$, several refinements and variants have been obtained for specific forbidden induced minors or for restricted input classes.
Often, stronger conclusions are obtained when the forbidden induced minor $H$ is restricted, for instance when $H$ is planar or complete bipartite.
Various papers also study induced minors through structural decompositions, width parameters, and separator properties, including treewidth, tree-independence number, and tree decompositions~\cite{campbell2023treewidth,choi2024excluding,chudnovsky2024induced,chudnovsky2026inducedminors,chudnovsky2025simplelayeredwheellikeconstruction,dallard2024treewidth1,dallard2024treewidth2,dallard2023treewidth3,hilaire2023treewidth,bonnet2023treewidth,bonamy2024sparse,chudnovsky2025coarsebalancedseparatorstreedecompositions}; pathwidth and path decompositions~\cite{bonnet2023excluding,hajebi2025polynomialboundspathwidth}; and separators~\cite{chudnovsky2026coarsebalancedseparatorsbicliqueinducedminorfree,chudnovsky2023dominated,chudnovsky2025coarsebalancedseparatorstreedecompositions,gajarsky2024taming,milanič2024tamevsferaldichotomy}.

These structural results have strong algorithmic consequences:
bounded tree-independence number yields polynomial-time algorithms for various problems, including Maximum Weight Independent Set~\cite{dallard2025computing,dallard2024treewidth2,dallard2023treewidth3}; separator-based techniques yield subexponential or quasi-polynomial algorithms in several hereditary settings~\cite{gartland2023quasi,korhonen2022induced}; and Baker-type decompositions give approximation schemes in bounded-degree induced-minor-free classes~\cite{hickingbotham2023induced}.

Several central conjectures in the area remain open, in particular for $H$-induced-minor-free graphs when $H$ is planar~\cite{dallard2023treewidth3,gartland2023quasi,bonnet2023treewidth,bonamy2024sparse,campbell2023treewidth,dallard2024treewidthversuscliquenumber}.

The variety of structural and algorithmic results on $H$-induced-minor-free graphs naturally leads to considering the problem of recognizing such classes, or, equivalently for fixed $H$, to considering the problem which asks whether an input graph contains $H$ as an induced minor.
Polynomial-time algorithms are known for several families of graphs $H$ and for some restricted input classes~\cite{golovach2013detecting,dallard2025sufficient,bousquet2025induced,eagling2023detecting}.
In fact, combining~\cite{dallard2025sufficient} and~\cite{eagling2023detecting}, we know that the problem is polynomial-time solvable for every graph $H$ on at most five vertices.
However, the general picture is not uniformly tractable: induced minor detection is \NP-hard for some fixed graphs $H$~\cite{fellows1995complexity}, even if $H$ is a tree~\cite{korhonen2022induced} or a subcubic graph without two adjacent degree-$3$ vertices~\cite{aboulker2024induced}.
Related hardness results also show that excluding a fixed induced minor does not automatically make induced variants of classical problems easy~\cite{aboulker2024induced}.

\paragraph*{Related work on \Gem-induced-minor-free graphs.}

The class of \Gem-induced-minor-free graphs has already appeared in several papers.
In 1991, Ponomarenko~\cite{ponomarenko_isomorphism_1991} studied the Graph Isomorphism problem in $H$-induced-minor-free graphs and considered the \Gem as one of the forbidden induced minors.\footnote{We remark that, as noted in~\cite{belmonte2018induced}, the proof of Ponomarenko contains a gap, which was fixed in~\cite{belmonte2018induced}.}
In 2018, Belmonte et al.~\cite{belmonte2018induced} proved that the class of $H$-induced-minor-free graphs has bounded clique-width if and only if $H$ is an induced minor of the \Gem or of $\overline{P_3 \cup 2K_1}$.\footnote{The graph $\overline{P_3 \cup 2K_1}$ is the complement of the disjoint union of a path on three vertices and two isolated vertices.}
We note that the bound on the clique-width is not explicitly stated and evidently large.
In the same paper, the authors also proved a dichotomy for the Graph Isomorphism problem:
it is polynomial-time solvable if $H$ is complete or an induced minor of the \Gem or of $\overline{P_3 \cup 2K_1}$, and is \textsf{GI}-complete otherwise.
Then, in 2019, B{\l}asiok et al.~\cite{blasiok2019induced} gave a decomposition theorem of \Gem-induced-minor-free graphs, which they used to show that the class is well-quasi-ordered by the induced minor relation.
Thus, the \Gem is one of the extremal graphs appearing in the known classifications for graph isomorphism, clique-width, and well-quasi-ordering.
Despite this, no explicit characterization of \Gem-induced-minor-free graphs was known.

A polynomial-time recognition algorithm for \Gem-induced-minor-free graphs can be obtained by using the Courcelle--Makowsky--Rotics theorem~\cite{courcelle_linear_2000} and the fact that $\Gem$-induced-minor-free graphs have bounded clique-width~\cite{belmonte2018induced}.
A second polynomial-time algorithm is given in~\cite{dallard2025sufficient,dallard2024induced}, and reduces the problem to a graph with no long induced paths and then applies a brute-force approach.
Neither of these algorithms is designed to be practical.

\paragraph*{Our results.}

Our approach considers specific $2$-separators $S$ of a graph $G$ and the components of $G-S$.
A separator $S = \{u,v\}$ is called a \emph{simple separator} if every component $J$ of $G-S$ satisfies at least one of two conditions: $J$ is a cograph complete to $S$, or $G[V(J)\cup S]$ has maximum degree at most two.
The characterization is as follows, where the \emph{Prism} denotes the complement of the $6$-vertex cycle (see also \cref{complement_C6}).

\begin{restatable}{theorem}{gemcharacterization}\label{full_characterization}
  A graph $G$ is $\Gem$-induced-minor-free if and only if, for every block $G'$ of $G$, at least one of the following holds:
  \begin{itemize}
    \item $G'$ admits a simple separator;
    \item $G'$ is a cograph or isomorphic to the Prism.
  \end{itemize}
\end{restatable}

For blocks on at least three vertices, the proof of \Cref{full_characterization} in \Cref{section:structural_characterization} treats connectivity exactly two and connectivity at least three separately.

Leveraging \Cref{full_characterization}, in \Cref{sec:recognition_algorithm}, we derive a practical and explicit linear-time recognition algorithm for \Gem-induced-minor-free graphs.

\begin{restatable}{theorem}{algoGem}\label[theorem]{correctness_runtime_reg}
  There exists a linear-time algorithm to decide if a given graph is \Gem-induced-minor-free.
\end{restatable}

In \Cref{section:clique_width}, we consider the clique-width of \Gem-induced-minor-free graphs and obtain the following theorem.

\begin{restatable}{theorem}{cwFive}\label[theorem]{clique_width_5}
  Every \Gem-induced-minor-free graph has clique-width at most $5$.
\end{restatable}
Moreover, we also show that this bound is tight (see \cref{theorem:cw_five_lower_bound}).
We also note that \Cref{clique_width_5} replaces the implicit and large bound on the clique-width of Belmonte et al.~\cite{belmonte2018induced}.
 
\section{Preliminaries}

All graphs are considered finite, simple, and undirected.
We use standard graph-theoretic terminology and refer the reader to~\cite{west2001introduction} for undefined notions.

Let $G$ be a graph.
We denote by $V(G)$ and $E(G)$ the vertex set and edge set of $G$, respectively.

For an induced subgraph $G'$ of $G$ and any vertex $v\in V(G)$, we define the \emph{neighborhood} of $v$ in $G'$ as $N_{G'}(v)=N_G(v)\cap V(G')$ and the \emph{degree} of $v$ in $G'$ as $d_{G'}(v)=|N_{G'}(v)|$.

For a set $S \subseteq V(G)$, we write $N_{G'}(S)= \bigcup_{w\in S} N_{G'}(w) \setminus S$.
When the graph $G'$ is clear from the context, we omit the subscripts.
Given two disjoint sets $A,B\subseteq V(G)$, we say that $A$ and $B$ are \emph{adjacent} if some vertex of $A$ has a neighbor in $B$.
If $A$ consists of a unique vertex $v$, then we may write that $v$ and $B$ are adjacent.
For $S\subseteq V(G)$, we denote by $G[S]$ the subgraph of $G$ induced by $S$, and by $G-S$ the graph $G[V(G)\setminus S]$.
For a vertex $v\in V(G)$, we may write $G-v$ instead of $G-\{v\}$.
A graph is said \emph{trivial} if it consists of a single vertex.

We denote by $P_n$ and $C_n$ the path and the cycle on $n$ vertices, respectively.
For a path with at least two vertices, its vertices of degree one are its \emph{endpoints}; its other vertices are its \emph{internal vertices}.
A path may consist of a single vertex, which is then both of its endpoints.
The complete graph on $n$ vertices is denoted by $K_n$.
The \emph{\Gem} is the graph obtained from a $P_4$ by adding a vertex adjacent to all the vertices of the path.
The \emph{Prism} is the complement of the $6$-vertex cycle, which can be defined as two vertex disjoint triangles plus a perfect matching (see \Cref{complement_C6}).

A \emph{separator} of $G$ is a set $S\subseteq V(G)$ such that $G-S$ is disconnected.
A \emph{$2$-separator} is a separator of size two.

A \emph{connected component} of $G$, or \emph{component} for short, is a maximal connected subgraph of $G$.
For an integer $k\geq 1$, the graph $G$ is \emph{$k$-connected} if $|V(G)|>k$ and $G-S$ is connected for every set $S\subseteq V(G)$ with $|S|<k$.
The \emph{connectivity} of a non-complete graph is the minimum size of a separator; the connectivity of $K_n$ is $n-1$.
A \emph{cut vertex} is a vertex whose deletion increases the number of connected components.
A \emph{block} of $G$ is a maximal connected subgraph of $G$ with no cut vertex.

We say that $G$ is \emph{$H$-free} if no induced subgraph of $G$ is isomorphic to $H$.
Note that $P_4$-free graphs are precisely \emph{cographs}, which are the graphs obtained recursively from the single-vertex graph $K_1$ by disjoint union and join~\cite{corneil1981complement}, where the \emph{join} of two vertex-disjoint graphs $G_1$ and $G_2$ is obtained from their disjoint union by adding all edges between $V(G_1)$ and $V(G_2)$.

The \emph{contraction} of an edge $uv \in E(G)$ is the operation that deletes vertices $u$ and $v$ and creates a new vertex adjacent precisely to $(N_G(u)\cup N_G(v))\setminus\{u,v\}$.
An \emph{induced minor} of $G$ is a graph obtained from $G$ by means of vertex deletions and edge contractions.
The induced minor relation is transitive, since two such sequences of operations can be concatenated.
Equivalently, $H$ is an induced minor of $G$ if and only if there exists a collection $\mathbb{X} = \{X_v \subseteq V(G) : v\in V(H)\}$ of pairwise disjoint non-empty subsets of $V(G)$ such that:
\begin{itemize}
  \item $G[X_v]$ is connected for every $v\in V(H)$; and
  \item for all distinct $u,v\in V(H)$, the sets $X_u$ and $X_v$ are adjacent in $G$ if and only if $uv\in E(H)$.
\end{itemize}
Such a collection $\mathbb{X}$ is called an \emph{induced minor model} of $H$ in $G$, and the sets $X_v$ are referred to as the \emph{bags} of $\mathbb{X}$.
We denote by $G[\mathbb{X}]$ the subgraph of $G$ induced by $\bigcup_{v\in V(H)}X_v$.
An induced minor model $\mathbb{X}$ is \emph{minimal} if no proper induced subgraph of $G[\mathbb{X}]$ contains $H$ as an induced minor.
We say that $G$ is \emph{$H$-induced-minor-free} if $H$ is not an induced minor of $G$.
When describing an induced minor model of the \Gem, we often list the bags corresponding to the four vertices of the $P_4$ in their order along the path, followed by the bag corresponding to the remaining vertex of the \Gem.

The \emph{clique-width} of a graph $G$ (see, e.g.,~\cite{courcelle1993handle}) is the minimum number of labels needed to construct $G$ by means of the following four operations: creating a vertex with one prescribed label, taking the disjoint union of two labeled graphs, adding all edges between vertices of two distinct labels, and changing the label of every vertex of one label to another label.
If $G$ can be obtained from those four operations using at most $k$ labels, then we say that there is a \emph{$k$-expression for $G$}.

\section{Helpful results}

This section presents some results that are useful for the proofs of our main results.

\begin{lemma}\label[lemma]{H_2_connnected_components_sufficient}
  Let $H$ be a $2$-connected graph, and $G$ be a graph that admits $H$ as an induced minor.
  Then, for every minimal induced minor model $\mathbb{X}$ of $H$ in $G$, the graph $G[\mathbb{X}]$ is $2$-connected.
\end{lemma}

\begin{proof}
  Let $\mathbb{X}$ be a minimal induced minor model of $H$ in $G$, and let $G' = G[\mathbb{X}]$.
  Suppose, towards a contradiction, that $G'$ is not $2$-connected.
  Then there exists a separator $S=\{u\}$ of $G'$.
  Let $a \in V(H)$ such that $u \in X_a$.

  First assume that $G'-X_a$ is disconnected.
  Then there exist two bags $X_p$ and $X_q$, with $p,q \in V(H) \setminus \{a\}$, that lie in different components of $G'-X_a$.
  By the definition of an induced minor model, two distinct bags of $\mathbb{X}$ are adjacent in $G'$ if and only if the corresponding vertices of $H$ are adjacent.
  Hence, $H-a$ is disconnected, contradicting that $H$ is $2$-connected.

  Thus, we may assume that $G'-X_a$ is connected.
  Since $S=\{u\}$ is a separator of $G'$, there exists a component $J$ of $G'-u$ such that $V(J)\subseteq X_a\setminus\{u\}$ and $J$ has no neighbor in any bag other than $X_a$.
  Moreover, $G[X_a\setminus V(J)]$ remains connected.
  Therefore, replacing $X_a$ by $X_a\setminus V(J)$ and leaving all other bags unchanged yields an induced minor model of $H$ in $G$.
  This model is contained in a proper induced subgraph of $G'$, contradicting the minimality of $\mathbb{X}$.
\end{proof}

We readily obtain the following result.

\begin{corollary}\label[corollary]{gem_connnected_components_sufficient}
  A graph $G$ admits a $2$-connected graph $H$ as an induced minor if and only if there exists a block of $G$ that admits $H$ as an induced minor.
\end{corollary}

We continue with two results regarding vertex degrees and induced minors.

\begin{lemma}\label[lemma]{imm_no_vertex_deg_1}
  Let $G$ be a graph and let $H$ be a graph with minimum degree at least $2$.
  Let $\mathbb{X}$ be a minimal induced minor model of $H$ in $G$, and $G' = G[\mathbb{X}]$.
  Then $G'$ has minimum degree at least~$2$.
\end{lemma}
\begin{proof}
  An isolated vertex of $G'$ would form a bag with no adjacent bag, contradicting the minimum degree of $H$.
  Thus $G'$ has no isolated vertex.
  Suppose, for a contradiction, that there exists a vertex $x \in V(G')$ with $d_{G'}(x)=1$.
  Since every vertex of $H$ has degree at least $2$, every bag of the induced minor model must have neighbors in at least two other bags.
  Hence, $x$ cannot be the only vertex in a bag and must belong to some bag $X_j \in \mathbb{X}$.

  Since $G[X_j]$ is connected and $d_{G'}(x)=1$, the unique neighbor of $x$ in $G'$ must lie in $X_j$.
  In particular, $x$ has no neighbor in any other bag.
  Thus, $x$ is a leaf of the connected graph $G[X_j]$.
  Therefore, removing $x$ from $X_j$ does not destroy the connectivity of the bag, that is, $G[X_j\setminus\{x\}]$ is still connected.

  Moreover, since $x$ has no neighbor in any other bag, no other bag loses a neighbor in $X_j$ when $x$ is removed.
  Hence, replacing $X_j$ by $X_j\setminus\{x\}$ yields another induced minor model of $H$ in $G$.
  This contradicts the minimality of $\mathbb{X}$.
\end{proof}

\begin{lemma}\label[lemma]{contracting_edge_2_preserve}
  Let $G$ be a graph and $ab \in E(G)$ such that $d(a) \leq 2$ and $d(b) \leq 2$, and $G'$ the graph obtained by contracting the edge $ab$.
  Then the $\Gem$ is an induced minor of $G$ if and only if it is an induced minor of~$G'$.
\end{lemma}

\begin{proof}
  If the \Gem is an induced minor of $G'$, then, as $G'$ is an induced minor of $G$, it follows directly that the \Gem is an induced minor of $G$.

  Assume now that the \Gem is an induced minor of $G$, and suppose, towards a contradiction, that the \Gem is not an induced minor of $G'$.
  Let $w \in V(G')$ denote the vertex obtained by contracting the edge $ab$.
  Then $N_{G'}(w)=N_G(\{a,b\})$.
  Let $\mathbb{X}$ be a minimal induced minor model of the $\Gem$ in $G$.
  Note that, by \Cref{imm_no_vertex_deg_1}, $G[\mathbb{X}]$ has minimum degree at least $2$.

  If neither $a$ nor $b$ belongs to the model, then $\mathbb{X}$ is also an induced minor model of the $\Gem$ in $G'$; a contradiction.
  If exactly one of $a$ and $b$ belongs to the model, say $a$, then $a$ has degree at most $1$ in $G[\mathbb{X}]$; a contradiction to the fact that $G[\mathbb{X}]$ has minimum degree $2$.
  If both $a$ and $b$ belong to the same bag $X \in \mathbb{X}$, then replacing $a$ and $b$ in $X$ by $w$ yields an induced minor model of the $\Gem$ in $G'$; a contradiction.
  Hence, we may assume that there exist two distinct bags $X_a, X_b \in \mathbb{X}$ such that $a \in X_a$ and $b \in X_b$.

  Observe that the $\Gem$ has only two vertices of degree at most $2$, and these two vertices are not adjacent.
  Since $ab \in E(G)$, and $a$ and $b$ belong to different bags, at least one of $X_a$ and $X_b$ must have neighbors in more than two other bags.
  Without loss of generality, assume that $X_a$ has neighbors in at least three different bags.
  Since $d(a)=2$, there must exist another vertex in $X_a$ that has a neighbor in at least one bag different from $X_b$.
  By the connectivity of $X_a$, it follows therefore that $a$ has a neighbor $a' \in X_a$.
  Let $\mathbb{X}'$ be obtained from $\mathbb{X}$ by replacing $X_a$ and $X_b$ with $X_a' = X_a \setminus \{a\}$ and $X_b' = X_b \cup \{a\}$, respectively.
  Note that the sets $X_a \setminus \{a\}$ and $X_b \cup \{a\}$ induce connected subgraphs of $G$, and that the edge $aa'$ has endpoints in both $X_a'$ and $X_b'$.
  Hence, $\mathbb{X}'$ is an induced minor model of the $\Gem$ in $G$, in which both $a$ and $b$ belong to the same bag.
  Thus, the previous case applies, and we conclude that $G'$ admits the $\Gem$ as an induced minor; a contradiction.
\end{proof} 
\section{Structural characterization}\label{section:structural_characterization}

This section is devoted to proving the characterization of $\Gem$-induced-minor-free graphs that we claim in \Cref{full_characterization}.
To do so, we consider graphs with connectivity $2$ and $3$-connected graphs independently, in \Cref{section:connectivity_2,section:connectivity_3_or_more}, respectively.
The proof of \Cref{full_characterization} is then given in \Cref{section:full_charac}.

\subsection{Connectivity 2}\label{section:connectivity_2}

We now turn to graphs of vertex connectivity exactly two.
First, we define notions that are central to our characterization.

\begin{definition}\label{thin_thick_components}
  Let $S=\{u,v\}$ be a separator of a $2$-connected graph $G$.
  We call a component $J$ of $G - S$
  \begin{enumerate}
    \item \emph{thin} if $G[V(J) \cup S]$ has maximum degree $2$, and
    \item \emph{thick} if $J$ is $P_4$-free and, for every vertex $w \in V(J)$, it holds that $S \subseteq N(w)$.
  \end{enumerate}
  We say that $S$ is \emph{simple} if every component $J$ of $G - S$ is thin or thick.
\end{definition}

Note that if $J$ is a thin component of $G-S$, then $G[V(J) \cup S]$ is either a cycle or a path with endpoints $u$ and $v$.
We make the following observation.
\begin{observation}\label[observation]{u_v_same_degree}
  Let $G$ be a graph and $S = \{u,v\}$ a simple separator of $G$.
  Then $d(u) = d(v)$, and, furthermore, $d(u) = d(v) = 2$ if and only if $G$ is a cycle.
\end{observation}

As part of our approach, we use the fact that the existence of a simple separator in a graph $G$ guarantees either that it is the unique simple separator of $G$ or that $G$ is a cycle.
The following lemma formalizes this claim.

\begin{lemma}\label[lemma]{unique_separator}
  Let $G$ be a $2$-connected graph.
  If $G$ admits a simple separator $S$, then either $G$ is a cycle or $S$ is the unique simple separator in $G$.
\end{lemma}

\begin{proof}

       If $G$ is a cycle, the conclusion holds.
    Suppose otherwise that $G$ is not a cycle and admits two distinct simple separators $S=\{u,v\}$ and $S'=\{u',v'\}$, with $u\in S\setminus S'$ and $u'\in S'\setminus S$.
    Given that $G$ is $2$-connected, all the vertices in $S \cup S'$ have degree at least three by \Cref{u_v_same_degree}.
    Write $N[z]=N(z)\cup\{z\}$ for the closed neighborhood of a vertex $z \in V(G)$.
    Since $d(u')>2$, it follows that $u'$ belongs to a thick component of $G-S$. Thus, we have $N[u']\setminus\{v\}\subseteq N[u]$.
    Moreover, every component of $G-S'$ contains a neighbor of $u'$, as $G$ is $2$-connected.
    If $v\in S'$, this implies that every component of $G-S'$ has a nonempty intersection with $N[u]$.
    If $v\notin S'$, it gives the same conclusion for all components except possibly the one containing $v$.
    That component is thick and not thin because $d(v)>2$, and hence contains a vertex $w\ne v$.
    Note that $w \in N(u')$, thus $N[u'] \setminus \{v\} \subseteq N[u]$ implies that $w \in N[u]$.
    Therefore, in either case every component of $G-S'$ contains a vertex in $N[u]$.
    But since $u\notin S'$, it follows that $G-S'$ is connected, contradicting the fact that $S'$ is a separator.
\end{proof}

We also consider the case where $G$ has no $2$-separator $S$ whose vertices both have degree greater than two.

\begin{lemma}\label[lemma]{no_separator_gem_im_free}
  Let $G$ be a graph with connectivity $2$.
  If $G$ does not admit a separator $S=\{u,v\}$ with $d(u)>2$ and $d(v)>2$, then $G$ is a cycle.
\end{lemma}

\begin{proof}

Assume that $G$ does not admit a separator $S=\{u,v\}$ with $d(u)>2$ and $d(v)>2$.
  If $G$ is a cycle, the claim holds.
  Suppose that $G$ is not a cycle.
  Note that $G$ is not a complete graph, since it has connectivity $2$ and thus would need to be $K_3$.

  If all vertices have degree at least three, any $2$-separator would contradict the assumption.
  Therefore, $G$ admits a vertex $w$ of degree two.
  Let $Q$ be the component containing $w$ in the subgraph of $G$ induced by its degree-two vertices.
  Since $G$ is connected and not a cycle, the component $Q$ is a path, possibly containing only $w$.
  Moreover, as $G$ is 2-connected, $N(V(Q))$ consists of exactly two vertices, which we denote by $a$ and $b$.
  Note that both $a$ and $b$ have degree greater than two by the choice of $Q$.
  Since $a$ and $b$ have degree greater than two, there must exist a vertex $c \in V(G) \setminus (V(Q) \cup \{a,b\})$.
  Hence, $\{a,b\}$ separates $Q$ from the rest of $G$, with $d(a) > 2$ and $d(b) > 2$, contradicting the assumption.
\end{proof}

We now state our characterization of $\Gem$-induced-minor-free graphs with connectivity~$2$.

\begin{theorem}\label[theorem]{2_connected_iff}
  Let $G$ be a graph with connectivity $2$.
  Then $G$ is $\Gem$-induced-minor-free if and only if either $G$ admits a simple separator or $G$ is isomorphic to $K_3$.
\end{theorem}

We prove the two implications of \Cref{2_connected_iff} separately in \Cref{gem_im_free_large_degree_sep_simple_section,gem_backward_implication_section}.

\subsubsection{Proof of \Cref{2_connected_iff}: the forward implication}\label{gem_im_free_large_degree_sep_simple_section}

When $G$ is not a cycle, \cref{no_separator_gem_im_free} guarantees that some $2$-separator $S=\{u,v\}$ of $G$ is such that $d(u)>2$ and $d(v)>2$.
Our next result states that $S$ is a simple separator of $G$.

\begin{lemma}\label{gem_im_free_large_degree_sep_simple}
  Let $G$ be a $2$-connected, $\Gem$-induced-minor-free graph.
  Then every separator $S=\{u,v\}$ with $d(u) > 2$ and $d(v) > 2$ is simple.
\end{lemma}

\begin{proof}
  We argue by induction on $|V(G)|$, assuming the statement for smaller $2$-connected \Gem-induced-minor-free graphs.
  Suppose that $S=\{u,v\}$ satisfies $d(u),d(v)>2$ and that a component $J$ of $G-S$ is neither thin nor thick.

  If every vertex of $J$ is adjacent to both $u$ and $v$, then $J$ (being neither thin nor thick) contains an induced $P_4$, which together with $u$ induces a \Gem.
  Thus $V(J)\nsubseteq N(u)\cap N(v)$.
  The $2$-connectivity of $G$ implies that every component of $G-S$ has $u$ and $v$ in its neighborhood.

  We first prove the following observation.
  Let $F$ be a connected subgraph of $G$, let $r\in V(F)$, and let $y\in V(G)\setminus V(F)$ have at least two neighbors in $V(F)$.
  Then there is a partition $(A,B)$ of $V(F)$ into two disjoint non-empty sets $A$ and $B$ such that $F[A]$ and $F[B]$ are connected, there is an edge of $F$ with one endpoint in each set, $r\in B$, and
  $A\cap N_G(y)\ne\emptyset$ and $B\cap N_G(y)\ne\emptyset$.
  To prove this, take a spanning tree $T$ of $F$ and root it at $r$.
  Among the neighbors of $y$ in $V(F)$, choose a vertex $a$ whose distance from $r$ in $T$ is maximum.
  Since $y$ has at least two distinct neighbors in $V(F)$, at least one of them differs from $r$, so $a\ne r$.
  Let $p$ be the parent of $a$ in $T$.
  Delete the edge $pa$ from $T$, and let $A$ and $B$ be the vertex sets of the resulting components of $T$ containing $a$ and $r$, respectively.
  These sets partition $V(F)$, both induce connected subgraphs of $F$, and the edge $pa$ joins them.
  Every vertex of $A\setminus\{a\}$ is a descendant of $a$ and has strictly greater distance from $r$ than $a$ does.
  By the choice of $a$, none of these vertices is adjacent to $y$.
  Thus $A\cap N_G(y)=\{a\}$, and every other neighbor of $y$ (there is at least one) in $V(F)$ belongs to $B$.

  In what follows, we show how to define the bags of an induced minor model of the \Gem in $G$: four bags for the induced $P_4$ and a fifth bag for the remaining vertex.

  \textbf{Case 1: $d_J(v)=1$ or $d_J(u)=1$.}
  By symmetry assume $d_J(v)=1$.
  Choose a shortest path $P$ between $u$ and $v$, with internal vertices in $J$, disregarding the edge $uv$ if present.
  Such a path exists because $J$ is connected and $\{u,v\} = N(V(J))$.
  Note that $V(P)$ either induces a path or a cycle, depending on whether $uv \in E(G)$.
  If $V(J) \subseteq V(P)$, then $J$ would be thin.
  Thus, $V(J)\setminus V(P)$ is nonempty, and connectedness of $J$ implies that some internal vertex of $P$ has a neighbor in this set.
  Let $w$ be the last such vertex when traversing $P$ from $u$ to $v$, and let $Q$ be the vertex set of the subpath from $w$ to the predecessor of $v$ on $P$ (since $d_J(v) = 1$).
  Observe that each vertex of $Q\setminus\{w\}$ has only its two path neighbors in $G$.
  The unique neighbor of $v$ in $J$ is the last vertex of $Q$.
  Put $F=G[(V(J)\cup\{u\})\setminus Q]$.

  We claim that $F$ is connected.
  If it were not, let $K$ be a component of $F$ not containing~$u$.
  In particular, $V(K) \subseteq V(J)\setminus Q$.
  There are no edges from $K$ to other components of $G-S$, to $v$, or to $Q\setminus\{w\}$, by the properties just established.
  There are also no edges from $K$ to another component of $F$.
  Consequently, $N(V(K)) = \{w\}$, and deleting $w$ would separate $K$ from $u$ in $G$, contradicting $2$-connectivity.
  Moreover, $w$ has two distinct neighbors in $F$: its predecessor on $P$ and a neighbor in $V(J)\setminus V(P)$.
  Applying the observation with $r=u$ and $y=w$, we obtain a partition $(A,B)$ of $V(F)$ such that $G[A]$ and $G[B]$ are connected, there is an edge between $A$ and $B$, each of $A$ and $B$ contains a neighbor of $w$, and $u\in B$.

  If $uv\in E(G)$, choose another component $J'$ of $G-S$.
  We can then define an induced minor model of the \Gem with first four bags $A,Q,\{v\},V(J')$ and fifth bag $B$.
  If $uv\notin E(G)$ but there are at least three components of $G-S$, choose distinct $J',J''\ne J$, use the same first four bags, and take as the fifth bag $B\cup V(J'')$.
  In both cases, we reach a contradiction with the assumption that $G$ is \Gem-induced-minor-free.

  It remains to consider the case where $uv\notin E(G)$ and $J'$ is the only component other than~$J$.
  Since $d_G(v)>2$, the vertex $v$ has at least two neighbors in $J'$.
  Apply the observation to $G[V(J')\cup\{u\}]$, with root $u$ and external vertex $v$, obtaining a partition into connected sets $A',B'$ with an edge between them, each containing a neighbor of $v$, and with $u\in B'$.
  Now consider the first four bags $A,Q,\{v\},A'$ and the fifth bag $B\cup B'$.
  This last bag is connected because both $B$ and $B'$ contain $u$.
  Thus these five bags form an induced minor model of the \Gem, again a contradiction.

  \textbf{Case 2: $d_J(u)\ge2$ and $d_J(v)\ge2$.}
  By symmetry, choose $w\in V(J)\setminus N(v)$ and $w'\in V(J)\cap N(v)$ with $ww'\in E(G)$; such an edge exists since $J$ is connected.
  Fix another component $J'$ of $G-S$.
  Note that $V(J')$ is a nonempty set, inducing a connected subgraph of $G$, and adjacent to both $u$ and $v$.

  First suppose $N(u)\cap V(J)=\{w,w'\}$.
  Choose a component $C$ of $J-\{w,w'\}$ containing a neighbor of $v$, which exists since $d_J(v)\ge2$ and $wv\notin E(G)$.
  It has a neighbor in $\{w,w'\}$ by connectedness of $J$.
  If $w$ is adjacent to $C$, consider the first four bags $V(C),\{w\},\{u\},V(J')$ and the fifth bag $\{w',v\}$.
  Otherwise $w'$ is adjacent to $C$; consider the first four bags $V(C),\{v\}\cup V(J'),\{u\},\{w\}$ and the fifth bag $\{w'\}$.
  Both are induced minor models of the \Gem, whether or not $uv$ is an edge.

  We may therefore assume $N(u)\cap V(J)\ne\{w,w'\}$.
  Let $D$ be the vertex set of the component of $G-\{w,w'\}$ containing $u$ and $v$; they are in the same component through $J'$.
  Form $H$ by contracting $ww'$ to a new vertex $q$ and deleting all vertices outside $D\cup\{q\}$.

  The graph $H$ is $2$-connected, and is an induced minor of $G$.
  Hence, $H$ is \Gem-induced-minor-free and has fewer vertices than $G$.

Observe that $d_H(v)=d_G(v)$, since $v$ is adjacent to $w'$ but not to $w$.
  The set $S$ is still a separator of $H$.
  Let $R$ be the component of $H-S$ containing $q$.
  Observe that $d_R(v) = d_J(v) \ge 2$, and thus $d_H(v) = d_G(v) > 2$.
  Also, $|V(R)| \ge 2$.
  Similarly, $d_R(u) \geq d_J(u) - 1$.
  If $d_R(u) = d_J(u) - 1$, then $u$ is adjacent to both $w$ and $w'$, and the assumption $N(u)\cap V(J)\ne\{w,w'\}$ gives $d_J(u)\ge 3$.
  So $d_R(u) \ge 2$ and $d_H(u)>2$.

  By induction $S$ is simple in $H$.
  Hence, $R$ is a component of $H-S$ that is thick but not thin, and $d_R(u),d_R(v)\ge 2$.
  Consequently, every vertex of $V(R)$ is adjacent to both $u$ and $v$.
  Choose a component $C$ of $G[V(R)\setminus\{q\}]$, and note that $C$ has a neighbor in $\{w,w'\}$, and every vertex of $C$ is adjacent to both $u$ and $v$.
  Moreover, since $u$ is adjacent to $q$ in $H$, at least one of $w,w'$ is adjacent to $u$ in $G$.

  If $uw\notin E(G)$, we may choose $C$ so that $w$ has a neighbor in $V(C)$.
  Indeed, since $G$ is $2$-connected, there exists a path in $G-w'$ connecting $w$ and $u$.
  Let $z$ be the vertex immediately after $w$ on this path.
  The subpath from $z$ to $u$ avoids both $w$ and $w'$, so $z\in D$.
  Moreover, $z\notin\{u,v\}$, since $w$ is adjacent to neither $u$ nor $v$.
  Thus, $z\in V(J)\cap D$, and the edge $wz$ gives the edge $qz$ in $H-S$.
  Hence, $z\in V(R)\setminus\{q\}$, and the component of $G[V(R)\setminus\{q\}]$ containing $z$ is a suitable choice for $C$.
  The following table now gives an induced minor model of the \Gem in every case.
  Row (i) applies when $uw\in E(G)$ and either $uw'\in E(G)$ or $w'$ is adjacent to~$C$.
  Row (ii) applies when $uw\in E(G)$, $uw'\notin E(G)$, and $w'$ is not adjacent to $C$; then $C$ is adjacent to~$w$.
  Row (iii) applies when $uw\notin E(G)$.
  \[
    \begin{array}{c|l|l}
      \text{Condition} & \text{First four bags}   & \text{Fifth bag} \\\hline
      \text{(i)}
                       & \{w\},\{w'\},\{v\},V(J') & \{u\}\cup V(C)   \\[2pt]
      \text{(ii)}
                       & \{w'\},\{w\},\{u\},V(J') & \{v\}\cup V(C)   \\[2pt]
      \text{(iii)}
                       & \{w\},V(C),\{u\},V(J')   & \{w',v\}
    \end{array}
  \]
  All bags are connected and pairwise disjoint.
  In each row, the first four bags contract to an induced $P_4$.
  Also, the fifth bag is adjacent to each of the first four bags, since every vertex of $C$ is adjacent to both $u$ and $v$ and the stated conditions give the other required edges.
  This contradiction completes the induction.
\end{proof}

We can now prove the following result, which almost immediately implies the forward implication of \Cref{2_connected_iff}.

\begin{lemma}\label[lemma]{2_connected_forward}
  Let $G$ be a $\Gem$-induced-minor-free graph with connectivity $2$.
  Then $G$ admits a unique simple separator or $G$ is a cycle.
\end{lemma}
\begin{proof}
  Suppose first that $G$ is a cycle.
  Then either $G$ is isomorphic to $K_3$, in which case $G$ does not admit any separator, or $G$ is a cycle of length at least $4$, in which case any two nonadjacent vertices form a simple separator.

  Now suppose that $G$ is not a cycle.
  Then \Cref{no_separator_gem_im_free} implies that there exists a separator $S=\{u, v\}$ with $d(u)>2$ and $d(v)>2$.
  By \Cref{gem_im_free_large_degree_sep_simple}, the separator $S$ is simple.
  Moreover, as $G$ is not a cycle, \Cref{unique_separator} guarantees that $S$ is the unique simple separator of $G$.
\end{proof}

The forward implication of \Cref{2_connected_iff} easily follows from \Cref{2_connected_forward}.
Indeed, note that any two nonadjacent vertices of a cycle form a simple separator, while $K_3$ does not admit any separator.

\subsubsection{Proof of \Cref{2_connected_iff}: the backward implication}\label{gem_backward_implication_section}

The backward implication is much simpler to derive, and is captured in \Cref{2_conn_backward}.
Let us first prove the following result on thick components.

\begin{lemma}\label[lemma]{all_uv_neigbour_then_cograph}
  Let $G$ be a $2$-connected graph, let $S=\{u,v\}$ be a separator, and let $J$ be a component of $G - S$.
  If $J$ is a thick component, then $G[V(J)\cup S]$ is a cograph.
  Moreover, if every component of $G - S$ is a thick component, then $G$ is a cograph.
\end{lemma}

\begin{proof}
  Cographs are closed under disjoint union and join.
  Since $J$ is thick, $G[V(J)\cup S]$ is the join of the cograph $J$ and the cograph $G[S]$, proving the first assertion.
  If every component of $G-S$ is thick, then $G$ is the join of $G[S]$ with the disjoint union of those components, so $G$ is a cograph as well.
\end{proof}

For the proof of the converse implication of \Cref{2_connected_iff}, we use the fact that contracting an edge in a thin component preserves $\Gem$-induced-minor-freeness.
More precisely, by \Cref{contracting_edge_2_preserve}, the resulting graph is $\Gem$-induced-minor-free if and only if the original graph is $\Gem$-induced-minor-free.

Our following result implies the backward implication of \Cref{2_connected_iff}.

\begin{lemma}\label[lemma]{2_conn_backward}
  Let $G$ be a $2$-connected graph.
  If $G$ admits a simple separator or $G$ is isomorphic to $K_3$, then $G$ is $\Gem$-induced-minor-free.
\end{lemma}

\begin{proof}
  Suppose for a contradiction that there exists a graph $G$ that satisfies the conditions of the lemma but contains the $\Gem$ as an induced minor.
  Among all such choices for $G$, consider one that is minimal with respect to the induced minor relation.
  If $G$ is a cycle, then of course $G$ would be $\Gem$-induced-minor-free.

  So suppose that $G$ is not a cycle and consider a simple separator $S=\{u,v\}$ of $G$.
  Then \Cref{u_v_same_degree} implies that $d(u)=d(v)>2$.

  If all components of $G-S$ are thick, then, by \Cref{all_uv_neigbour_then_cograph}, $G$ would be a cograph, and thus $\Gem$-induced-minor-free.
  So $G-S$ must admit at least one component $J$ which is thin but not thick.
  In particular, $J$ is a path with at least $2$ vertices.
  Hence, there exists an edge $ab \in E(J)$ such that $d_G(a) = d_G(b) = 2$.
  Let $G'$ be the graph obtained from $G$ by contracting the edge $ab$.
  The contraction leaves the other components of $G-S$ unchanged.
  In particular, $G'$ is still $2$-connected and $S$ is still simple.
  By the choice of $G$, it must hold that $G'$ is $\Gem$-induced-minor-free.
  However, \Cref{contracting_edge_2_preserve} implies that $G$ is also $\Gem$-induced-minor-free, a contradiction.
\end{proof} 
\subsection{Connectivity at least 3}\label{section:connectivity_3_or_more}

In this section, we focus on $3$-connected graphs, that is, graphs with connectivity at least $3$.

In 1991, Ponomarenko~\cite{ponomarenko_isomorphism_1991} proved the following result.

\begin{theorem}[Ponomarenko~\cite{ponomarenko_isomorphism_1991}]\label{ponomarenko_3_connected}
  Every 3-connected $\Gem$-induced-minor-free graph $G$ is either a cograph or has a set $S\subseteq V(G)$ such that $G[S]$ is isomorphic to $P_4$ and every connected component of $G - S$ is a cograph.
\end{theorem}

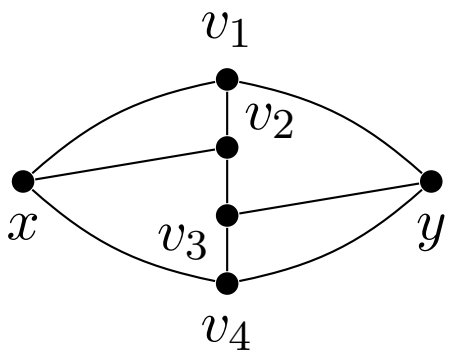
\begin{figure}[htpb]
  \centering
  \begin{tikzpicture}[scale=0.45]
    \node[circle, fill=black, inner sep=1.5pt, label=above:$v_1$] (v1) at (0,1.5) {};
    \node[circle, fill=black, inner sep=1.5pt, label={[label distance=-3pt, yshift=-2pt]5:$v_2$}] (v2) at (0,0.5) {};
    \node[circle, fill=black, inner sep=1.5pt, label={[label distance=-3pt, yshift=2pt]185:$v_3$}] (v3) at (0,-0.5) {};
    \node[circle, fill=black, inner sep=1.5pt, label=below:$v_4$] (v4) at (0,-1.5) {};
    \node[circle, fill=black, inner sep=1.5pt, label=below:$x$] (x) at (-3,0) {};
    \node[circle, fill=black, inner sep=1.5pt, label=below:$y$] (y) at (3,0) {};

    \draw[] (v1) -- (v2);
    \draw[] (v2) -- (v3);
    \draw[] (v3) -- (v4);
    \draw[] (x) to[bend left=15] (v1);
    \draw[] (x) -- (v2);
    \draw[] (x) to[bend right=15] (v4);

    \draw[] (y) to[bend right=15] (v1);
    \draw[] (y) -- (v3);
    \draw[] (y) to[bend left=15] (v4);
  \end{tikzpicture}
  \caption{The Prism}\label{complement_C6}
\end{figure}

We improve upon Ponomarenko's result by providing a characterization of $3$-connected $\Gem$-induced-minor-free graphs.
Specifically, we show that the class of $3$-connected $\Gem$-induced-minor-free graphs exactly consists of the class of $3$-connected cographs plus one additional graph, which is the Prism; see \Cref{complement_C6} for an illustration.

We now prove the main technical contribution of this section.
\begin{lemma}\label[lemma]{3_connected_and_P4}
  Let $G$ be a $3$-connected, $\Gem$-induced-minor-free graph that admits a set $S \subseteq V(G)$ such that $G[S]$ is isomorphic to $P_4$.
  If every connected component of $G - S$ is a cograph, then $G$ is isomorphic to the Prism.
\end{lemma}

\begin{proof}

In what follows, we consider different cases and describe how to define the bags of an induced minor model of the \Gem in $G$, thereby obtaining a contradiction. In each case, the model consists of four bags corresponding to the induced $P_4$ and a fifth bag corresponding to the remaining vertex, which has a neighbor in each of the first four bags.
      
    Let $P=G[S]$, and label its vertices $v_1,v_2,v_3,v_4$ in their order along $P$. First, note that every vertex of $S$ has a neighbor outside $S$, since $G$ is $3$-connected.
    Every component of $G-S$ has at least three neighbors in $S$, and it cannot have four, since contracting it to a single vertex would yield a \Gem.
    Thus every component has exactly three neighbors in $S$, and at least two components have different neighborhoods in $S$. Let $J_1$ and $J_2$ be two such components in $G-S$. 

    If the intersection of the neighborhoods of $J_1$ and $J_2$ in $S$ is a pair other than $\{v_1,v_4\}$, then, up to symmetry, the following table specifies the bags of an induced minor model of the \Gem for each possible neighborhoods of $J_1$ and $J_2$; see also \Cref{J_not_endpoints}.
    \begingroup
    \small\setlength{\arraycolsep}{3pt}
    \[
      \begin{array}{c|c|c|c}
        N(V(J_1))       & N(V(J_2))       & \text{First four bags}         & \text{Fifth bag}  \\\hline
        \{v_1,v_2,v_3\} & \{v_1,v_2,v_4\} & \{v_1\},V(J_1),\{v_3\},\{v_4\} & V(J_2)\cup\{v_2\} \\
        \{v_1,v_2,v_3\} & \{v_1,v_3,v_4\} & V(J_1),\{v_1\},V(J_2),\{v_4\}  & \{v_2,v_3\}       \\
        \{v_1,v_2,v_3\} & \{v_2,v_3,v_4\} & \{v_1\},V(J_1),\{v_3\},\{v_4\} & V(J_2)\cup\{v_2\}
      \end{array}
    \]
    \endgroup

  \begin{figure}[htpb]
    \centering
    \begin{minipage}[b]{.32\linewidth}
      \centering
      \begin{tikzpicture}[scale=0.45]
        \begin{scope}[on background layer]
          \fill[blue!20] (0,1.5) circle (0.3);
          \fill[blue!20] (0,-0.5) circle (0.3);
          \fill[blue!20] (0,-1.5) circle (0.3);
        \end{scope}

        \draw[fill=blue!20] (-3,0) ellipse (0.8 and 0.5);
        \draw[] (3,0) ellipse (0.8 and 0.5);

        \node[circle, fill=black, inner sep=1.5pt, label=above:$v_1$] (v1) at (0,1.5) {};
        \node[circle, fill=black, inner sep=1.5pt, label={[label distance=-3pt, yshift=-2pt]5:$v_2$}] (v2) at (0,0.5) {};
        \node[circle, fill=black, inner sep=1.5pt, label={[label distance=-3pt, yshift=2pt]185:$v_3$}] (v3) at (0,-0.5) {};
        \node[circle, fill=black, inner sep=1.5pt, label=below:$v_4$] (v4) at (0,-1.5) {};

        \draw[] (v1) -- (v2);
        \draw[] (v2) -- (v3);
        \draw[blue, thick] (v3) -- (v4);

        \draw[blue, thick] (-2.2,0) to[bend left=15] (v1);
        \draw[] (-2.2,0) -- (v2);
        \draw[blue, thick] (-2.2,0) -- (v3);

        \draw[] (2.2,0) to[bend right=15] (v1);
        \draw[] (2.2,0) -- (v2);
        \draw[] (2.2,0) to[bend left=15] (v4);

        \node at (-3,0) {$J_1$};
        \node at (3,0) {$J_2$};
      \end{tikzpicture}
    \end{minipage}
    \hfill
    \begin{minipage}[b]{.32\linewidth}
      \centering
      \begin{tikzpicture}[scale=0.45]
        \begin{scope}[on background layer]
          \fill[blue!20] (0,1.5) circle (0.3);
          \fill[blue!20] (0,-1.5) circle (0.3);
        \end{scope}

        \draw[fill=blue!20] (-3,0) ellipse (0.8 and 0.5);
        \draw[fill=blue!20] (3,0) ellipse (0.8 and 0.5);

        \node[circle, fill=black, inner sep=1.5pt, label=above:$v_1$] (v1) at (0,1.5) {};
        \node[circle, fill=black, inner sep=1.5pt, label={[label distance=-3pt, yshift=-2pt]5:$v_2$}] (v2) at (0,0.5) {};
        \node[circle, fill=black, inner sep=1.5pt, label={[label distance=-3pt, yshift=2pt]185:$v_3$}] (v3) at (0,-0.5) {};
        \node[circle, fill=black, inner sep=1.5pt, label=below:$v_4$] (v4) at (0,-1.5) {};

        \draw[] (v1) -- (v2);
        \draw[] (v2) -- (v3);
        \draw[] (v3) -- (v4);

        \draw[blue, thick] (-2.2,0) to[bend left=15] (v1);
        \draw[] (-2.2,0) -- (v2);
        \draw[] (-2.2,0) -- (v3);

        \draw[blue, thick] (2.2,0) to[bend right=15] (v1);
        \draw[] (2.2,0) -- (v3);
        \draw[blue, thick] (2.2,0) to[bend left=15] (v4);

        \node at (-3,0) {$J_1$};
        \node at (3,0) {$J_2$};
      \end{tikzpicture}
    \end{minipage}
    \hfill
    \begin{minipage}[b]{.28\linewidth}
      \centering
      \begin{tikzpicture}[scale=0.45]

        \begin{scope}[on background layer]
          \fill[blue!20] (0,1.5) circle (0.3);
          \fill[blue!20] (0,-0.5) circle (0.3);
          \fill[blue!20] (0,-1.5) circle (0.3);
        \end{scope}

        \draw[fill=blue!20] (-3,0) ellipse (0.8 and 0.5);
        \draw[] (3,0) ellipse (0.8 and 0.5);

        \node[circle, fill=black, inner sep=1.5pt, label=above:$v_1$] (v1) at (0,1.5) {};
        \node[circle, fill=black, inner sep=1.5pt, label={[label distance=-3pt, yshift=-2pt]5:$v_2$}] (v2) at (0,0.5) {};
        \node[circle, fill=black, inner sep=1.5pt, label={[label distance=-3pt, yshift=2pt]185:$v_3$}] (v3) at (0,-0.5) {};
        \node[circle, fill=black, inner sep=1.5pt, label=below:$v_4$] (v4) at (0,-1.5) {};

        \draw[] (v1) -- (v2);
        \draw[] (v2) -- (v3);
        \draw[blue, thick] (v3) -- (v4);

        \draw[blue, thick] (-2.2,0) to[bend left=15] (v1);
        \draw[] (-2.2,0) -- (v2);
        \draw[blue, thick] (-2.2,0) -- (v3);

        \draw[] (2.2,0) -- (v2);
        \draw[] (2.2,0) -- (v3);
        \draw[] (2.2,0) to[bend left=15] (v4);

        \node at (-3,0) {$J_1$};
        \node at (3,0) {$J_2$};
      \end{tikzpicture}
    \end{minipage}
    \caption{
    The cases of \Cref{3_connected_and_P4} where $N(V(J_1))\cap N(V(J_2))$ is a two-element subset of $S$ different from the set $\{v_1,v_4\}$ of endpoints of $P$.}
    \label{J_not_endpoints}
  \end{figure}
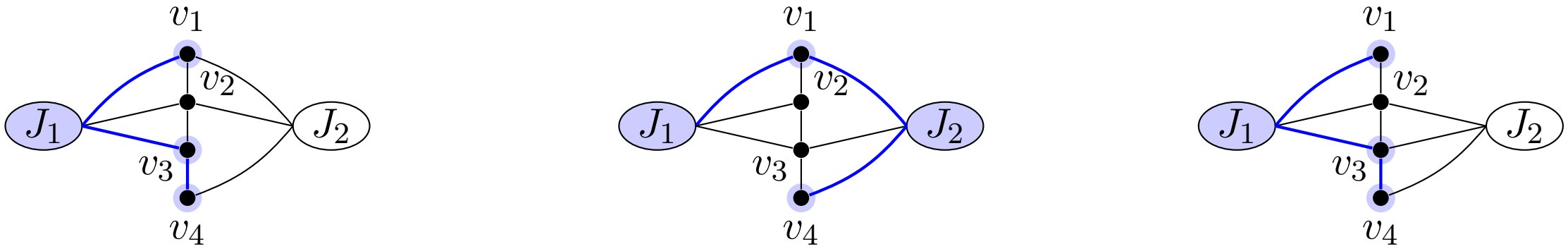

Hence, every component of $G-S$ must be adjacent to both endpoints of $P$ and to exactly one vertex of $\{v_2, v_3\}$.
    We may therefore assume that $N(V(J_1))\cap S = \{v_1, v_2, v_4\}$ and $N(V(J_2))\cap S = \{v_1, v_3, v_4\}$.

    If a third component $J_3$ exists in $G-S$, we may assume by symmetry that $N(V(J_3)) \cap S=N(V(J_1))\cap S$.
    Then the first four bags $V(J_1),\{v_2\},\{v_3\},V(J_2)$, with the fifth bag $V(J_3)\cup\{v_1,v_4\}$, form an induced minor model of the \Gem; see \Cref{three_components}.
    Thus $J_1,J_2$ are the only components in $G-S$.

      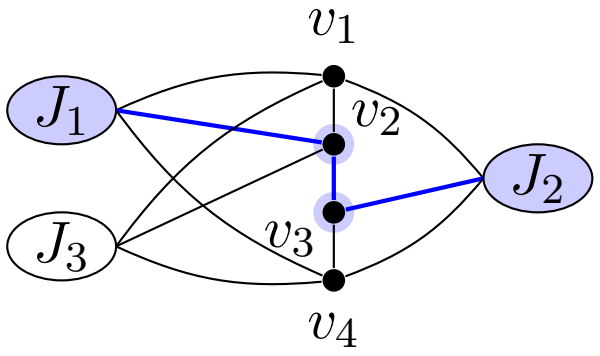
\begin{figure}[htpb]
    \centering
    \begin{minipage}[b]{.98\linewidth}
      \centering
      \begin{tikzpicture}[scale=0.45]

        \begin{scope}[on background layer]
          \fill[blue!20] (0,0.5) circle (0.3);
          \fill[blue!20] (0,-0.5) circle (0.3);
        \end{scope}

        \draw[fill=blue!20] (-4,1) ellipse (0.8 and 0.5);
        \draw[] (-4,-1) ellipse (0.8 and 0.5);
        \draw[fill=blue!20] (3,0) ellipse (0.8 and 0.5);

        \node[circle, fill=black, inner sep=1.5pt, label=above:$v_1$] (v1) at (0,1.5) {};
        \node[circle, fill=black, inner sep=1.5pt, label={[label distance=-3pt, yshift=-2pt]5:$v_2$}] (v2) at (0,0.5) {};
        \node[circle, fill=black, inner sep=1.5pt, label={[label distance=-3pt, yshift=2pt]185:$v_3$}] (v3) at (0,-0.5) {};
        \node[circle, fill=black, inner sep=1.5pt, label=below:$v_4$] (v4) at (0,-1.5) {};

        \draw[] (v1) -- (v2);
        \draw[blue, thick] (v2) -- (v3);
        \draw[] (v3) -- (v4);

        \draw[] (-3.2,1) to[bend left=15] (v1);
        \draw[blue, thick] (-3.2,1) -- (v2);
        \draw[] (-3.2,1) to[bend right=15] (v4);

        \draw[] (-3.2,-1) to[bend left=15] (v1);
        \draw[] (-3.2,-1) -- (v2);
        \draw[] (-3.2,-1) to[bend right=15] (v4);

        \draw[] (2.2,0) to[bend right=15] (v1);
        \draw[blue, thick] (2.2,0) -- (v3);
        \draw[] (2.2,0) to[bend left=15] (v4);

        \node at (-4,1) {$J_1$};
        \node at (-4,-1) {$J_3$};
        \node at (3,0) {$J_2$};

      \end{tikzpicture}
      \label{J_three_components}
    \end{minipage}
    \caption{
      Cases of \Cref{3_connected_and_P4} where $G-S$ has at least three components.}
    \label{three_components}
  \end{figure}

    Now assume that one of the components is nontrivial, say $|V(J_1)| > 1$.
    First, let $w_1\in V(J_1)$ be a vertex with exactly one neighbor in $S$.
    If that neighbor is $v_1$ or $v_4$, choose a component $C$ of $J_1-w_1$ containing a neighbor of $v_2$. Note that $w_1$ has a neighbor in $C$, since $J_1$ is connected.
    If $w_1$ is adjacent to $v_1$, consider the first four bags $\{w_1\},\{v_1\},V(J_2),\{v_4\}$ and the fifth bag $V(C)\cup\{v_2,v_3\}$. If $w_1$ is adjacent to $v_4$, exchange $v_1,v_4$ in the first four bags; see also \Cref{one_neigbour_endpoint}.

    If the unique neighbor of $w_1$ in $S$ is $v_2$, choose a component $C$ of $J_1-w_1$ that contains a neighbor of $v_4$.
    The component $C$ has at least two neighbors in $S$: otherwise deleting $w_1$ and the sole neighbor of $C$ in $S$ would separate $C$ from $J_2$, contradicting that $G$ is $3$-connected. 
    Thus $C$ is also adjacent to $v_1$ or $v_2$, and it is adjacent to $w_1$ since $J_1$ is connected.
    Consider the first four bags $\{w_1\},\{v_2\},\{v_3\},V(J_2)$, as illustrated in \Cref{one_neigbour_endpoint}.
    If $C$ is adjacent to $v_2$, the fifth bag is $V(C)\cup\{v_4\}$; otherwise it is $V(C)\cup\{v_1,v_4\}$.

  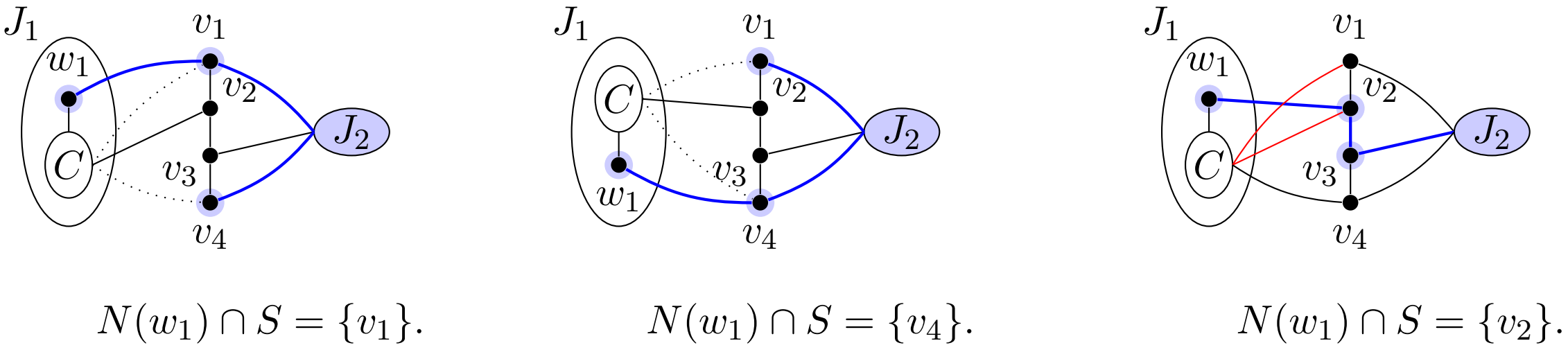
\begin{figure}[htpb]
    \centering
    \begin{minipage}[b]{.32\linewidth}
      \centering
      \begin{tikzpicture}[scale=0.45]
        \begin{scope}[on background layer]
          \fill[blue!20] (0,1.5) circle (0.3);
          \fill[blue!20] (-3,0.7) circle (0.3);
          \fill[blue!20] (0,-1.5) circle (0.3);
        \end{scope}

        \draw[fill=blue!20] (3,0) ellipse (0.8 and 0.5);

        \draw[] (-3,0) ellipse (1 and 2);

        \draw[] (-3,-0.7) ellipse (0.5 and 0.7);

        \node[circle, fill=black, inner sep=1.5pt, label=above:$v_1$] (v1) at (0,1.5) {};
        \node[circle, fill=black, inner sep=1.5pt, label={[label distance=-3pt, yshift=-2pt]5:$v_2$}] (v2) at (0,0.5) {};
        \node[circle, fill=black, inner sep=1.5pt, label={[label distance=-3pt, yshift=2pt]185:$v_3$}] (v3) at (0,-0.5) {};
        \node[circle, fill=black, inner sep=1.5pt, label=below:$v_4$] (v4) at (0,-1.5) {};

        \node[circle, fill=black, inner sep=1.5pt, label=above:$w_1$] (w1) at (-3,0.7) {};

        \draw[] (v1) -- (v2);
        \draw[] (v2) -- (v3);
        \draw[] (v3) -- (v4);

        \draw[blue, thick] (w1) to[bend left=15] (v1);
        \draw[] (-2.5, -0.7) -- (v2);
        \draw[dotted, thin] (-2.5, -0.7) to[bend left=15] (v1);
        \draw[dotted, thin] (-2.5, -0.7) to[bend right=15] (v4);
        \draw[] (w1) -- (-3, 0);

        \draw[blue, thick] (2.2,0) to[bend right=15] (v1);
        \draw[] (2.2,0) -- (v3);
        \draw[blue, thick] (2.2,0) to[bend left=15] (v4);

        \node at (3,0) {$J_2$};
        \node at (-4,2.3) {$J_1$};
        \node at (-3,-0.7) {$C$};
      \end{tikzpicture}
      \hfill
      \vspace{2mm}
      $N(w_1)\cap S=\{v_1\}$.
      
    \end{minipage}
    \begin{minipage}[b]{.32\linewidth}
      \centering
      \begin{tikzpicture}[scale=0.45]
        \begin{scope}[on background layer]
          \fill[blue!20] (0,1.5) circle (0.3);
          \fill[blue!20] (-3,-0.7) circle (0.3);
          \fill[blue!20] (0,-1.5) circle (0.3);
        \end{scope}

        \draw[fill=blue!20] (3,0) ellipse (0.8 and 0.5);

        \draw[] (-3,0) ellipse (1 and 2);

        \draw[] (-3,0.7) ellipse (0.5 and 0.7);

        \node[circle, fill=black, inner sep=1.5pt, label=above:$v_1$] (v1) at (0,1.5) {};
        \node[circle, fill=black, inner sep=1.5pt, label={[label distance=-3pt, yshift=-2pt]5:$v_2$}] (v2) at (0,0.5) {};
        \node[circle, fill=black, inner sep=1.5pt, label={[label distance=-3pt, yshift=2pt]185:$v_3$}] (v3) at (0,-0.5) {};
        \node[circle, fill=black, inner sep=1.5pt, label=below:$v_4$] (v4) at (0,-1.5) {};

        \node[circle, fill=black, inner sep=1.5pt, label=below:$w_1$] (w1) at (-3,-0.7) {};

        \draw[] (v1) -- (v2);
        \draw[] (v2) -- (v3);
        \draw[] (v3) -- (v4);

        \draw[blue, thick] (w1) to[bend right=15] (v4);
        \draw[] (-2.5, 0.7) -- (v2);
        \draw[dotted, thin] (-2.5, 0.7) to[bend left=15] (v1);
        \draw[dotted, thin] (-2.5, 0.7) to[bend right=15] (v4);
        \draw[] (w1) -- (-3, 0);

        \draw[blue, thick] (2.2,0) to[bend right=15] (v1);
        \draw[] (2.2,0) -- (v3);
        \draw[blue, thick] (2.2,0) to[bend left=15] (v4);

        \node at (3,0) {$J_2$};
        \node at (-4,2.3) {$J_1$};
        \node at (-3,0.7) {$C$};
      \end{tikzpicture}
      \hfill
      \vspace{2mm}
      $N(w_1)\cap S=\{v_4\}$.
      
    \end{minipage}
           \hfill
    \begin{minipage}[b]{.32\linewidth}
      \centering
      \begin{tikzpicture}[scale=0.45]
        \begin{scope}[on background layer]
          \fill[blue!20] (0,0.5) circle (0.3);
          \fill[blue!20] (-3,0.7) circle (0.3);
          \fill[blue!20] (0,-0.5) circle (0.3);
        \end{scope}

        \draw[fill=blue!20] (3,0) ellipse (0.8 and 0.5);

        \draw[] (-3,0) ellipse (1 and 2);

        \draw[] (-3,-0.7) ellipse (0.5 and 0.7);

        \node[circle, fill=black, inner sep=1.5pt, label=above:$v_1$] (v1) at (0,1.5) {};
        \node[circle, fill=black, inner sep=1.5pt, label={[label distance=-3pt, yshift=-2pt]5:$v_2$}] (v2) at (0,0.5) {};
        \node[circle, fill=black, inner sep=1.5pt, label={[label distance=-3pt, yshift=2pt]185:$v_3$}] (v3) at (0,-0.5) {};
        \node[circle, fill=black, inner sep=1.5pt, label=below:$v_4$] (v4) at (0,-1.5) {};

        \node[circle, fill=black, inner sep=1.5pt, label=above:$w_1$] (w1) at (-3,0.7) {};

        \draw[] (v1) -- (v2);
        \draw[blue, thick] (v2) -- (v3);
        \draw[] (v3) -- (v4);

        \draw[blue, thick] (w1) -- (v2);
        \draw[red] (-2.5, -0.7) -- (v2);
        \draw[red] (-2.5, -0.7) to[bend left=15] (v1);
        \draw[] (-2.5, -0.7) to[bend right=15] (v4);
        \draw[] (w1) -- (-3, 0);

        \draw[] (2.2,0) to[bend right=15] (v1);
        \draw[blue, thick] (2.2,0) -- (v3);
        \draw[] (2.2,0) to[bend left=15] (v4);

        \node at (3,0) {$J_2$};
        \node at (-4,2.3) {$J_1$};
        \node at (-3,-0.7) {$C$};
      \end{tikzpicture}
      \hfill
      \vspace{2mm}
      $N(w_1)\cap S=\{v_2\}$.
      
    \end{minipage}
    \caption{The case of \Cref{3_connected_and_P4} with $|N(w_1)\cap S|=1$. Dotted edges are optional; at least one red edge is present in the rightmost figure.}
\label{one_neigbour_endpoint}
  \end{figure}

    If a vertex $w\in V(J_1)$ has exactly two neighbors in $S$, the following table defines the bags of an induced minor model of the \Gem for each possible neighborhood; see also \Cref{two_neigbours}.
    \[
      \begin{array}{c|c|c}
        N(w)\cap S  & \text{First four bags}        & \text{Fifth bag}  \\\hline
        \{v_1,v_2\} & \{w\},\{v_1\},V(J_2),\{v_4\}  & \{v_2,v_3\}       \\
        \{v_2,v_4\} & \{w\},\{v_4\},V(J_2),\{v_1\}  & \{v_2,v_3\}       \\
        \{v_1,v_4\} & \{w\},\{v_4\},\{v_3\},\{v_2\} & V(J_2)\cup\{v_1\}
      \end{array}
    \]

  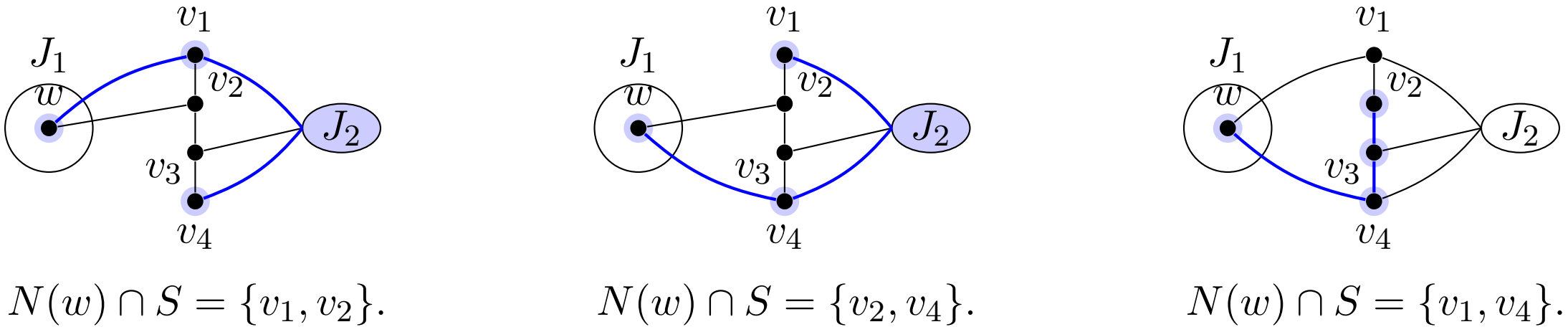
\begin{figure}[htbp]
    \centering
    \begin{minipage}[b]{.32\linewidth}
      \centering
      \begin{tikzpicture}[scale=0.45]
        \begin{scope}[on background layer]
          \fill[blue!20] (0,1.5) circle (0.3);
          \fill[blue!20] (0,-1.5) circle (0.3);
          \fill[blue!20] (-3,0) circle (0.3);
        \end{scope}

        \draw[fill=blue!20] (3,0) ellipse (0.8 and 0.5);
        \draw[] (-3,0) ellipse (0.9 and 0.9);

        \node[circle, fill=black, inner sep=1.5pt, label=above:$v_1$] (v1) at (0,1.5) {};
        \node[circle, fill=black, inner sep=1.5pt, label={[label distance=-3pt, yshift=-2pt]5:$v_2$}] (v2) at (0,0.5) {};
        \node[circle, fill=black, inner sep=1.5pt, label={[label distance=-3pt, yshift=2pt]185:$v_3$}] (v3) at (0,-0.5) {};
        \node[circle, fill=black, inner sep=1.5pt, label=below:$v_4$] (v4) at (0,-1.5) {};

        \node[circle, fill=black, inner sep=1.5pt, label=above:$w$] (w1) at (-3,0) {};

        \draw[] (v1) -- (v2);
        \draw[] (v2) -- (v3);
        \draw[] (v3) -- (v4);

        \draw[blue, thick] (w1) to[bend left=15] (v1);
        \draw[] (w1) -- (v2);

        \draw[blue, thick] (2.2,0) to[bend right=15] (v1);
        \draw[] (2.2,0) -- (v3);
        \draw[blue, thick] (2.2,0) to[bend left=15] (v4);

        \node at (3,0) {$J_2$};
        \node at (-3,1.5) {$J_1$};
      \end{tikzpicture}
      \vspace{2mm}
      $N(w)\cap S=\{v_1,v_2\}$.
    \end{minipage}
    \hfill
    \begin{minipage}[b]{.32\linewidth}
      \centering
      \begin{tikzpicture}[scale=0.45]
        \begin{scope}[on background layer]
          \fill[blue!20] (0,1.5) circle (0.3);
          \fill[blue!20] (0,-1.5) circle (0.3);
          \fill[blue!20] (-3,0) circle (0.3);
        \end{scope}

        \draw[fill=blue!20] (3,0) ellipse (0.8 and 0.5);
        \draw[] (-3,0) ellipse (0.9 and 0.9);

        \node[circle, fill=black, inner sep=1.5pt, label=above:$v_1$] (v1) at (0,1.5) {};
        \node[circle, fill=black, inner sep=1.5pt, label={[label distance=-3pt, yshift=-2pt]5:$v_2$}] (v2) at (0,0.5) {};
        \node[circle, fill=black, inner sep=1.5pt, label={[label distance=-3pt, yshift=2pt]185:$v_3$}] (v3) at (0,-0.5) {};
        \node[circle, fill=black, inner sep=1.5pt, label=below:$v_4$] (v4) at (0,-1.5) {};

        \node[circle, fill=black, inner sep=1.5pt, label=above:$w$] (w1) at (-3,0) {};

        \draw[] (v1) -- (v2);
        \draw[] (v2) -- (v3);
        \draw[] (v3) -- (v4);

        \draw[] (w1) -- (v2);
        \draw[blue, thick] (w1) to[bend right=15] (v4);

        \draw[blue, thick] (2.2,0) to[bend right=15] (v1);
        \draw[] (2.2,0) -- (v3);
        \draw[blue, thick] (2.2,0) to[bend left=15] (v4);

        \node at (3,0) {$J_2$};
        \node at (-3,1.5) {$J_1$};
      \end{tikzpicture}
      \vspace{2mm}
      $N(w)\cap S=\{v_2,v_4\}$.
    \end{minipage}
    \hfill
    \begin{minipage}[b]{.32\linewidth}
      \centering
      \begin{tikzpicture}[scale=0.45]
        \begin{scope}[on background layer]
          \fill[blue!20] (0,0.5) circle (0.3);
          \fill[blue!20] (0,-0.5) circle (0.3);
          \fill[blue!20] (0,-1.5) circle (0.3);
          \fill[blue!20] (-3,0) circle (0.3);
        \end{scope}

        \draw[] (3,0) ellipse (0.8 and 0.5);
        \draw[] (-3,0) ellipse (0.9 and 0.9);

        \node[circle, fill=black, inner sep=1.5pt, label=above:$v_1$] (v1) at (0,1.5) {};
        \node[circle, fill=black, inner sep=1.5pt, label={[label distance=-3pt, yshift=-2pt]5:$v_2$}] (v2) at (0,0.5) {};
        \node[circle, fill=black, inner sep=1.5pt, label={[label distance=-3pt, yshift=2pt]185:$v_3$}] (v3) at (0,-0.5) {};
        \node[circle, fill=black, inner sep=1.5pt, label=below:$v_4$] (v4) at (0,-1.5) {};

        \node[circle, fill=black, inner sep=1.5pt, label=above:$w$] (w1) at (-3,0) {};

        \draw[] (v1) -- (v2);
        \draw[blue, thick] (v2) -- (v3);
        \draw[blue, thick] (v3) -- (v4);

        \draw[] (w1) to[bend left=15] (v1);
        \draw[blue, thick] (w1) to[bend right=15] (v4);

        \draw[] (2.2,0) to[bend right=15] (v1);
        \draw[] (2.2,0) -- (v3);
        \draw[] (2.2,0) to[bend left=15] (v4);

        \node at (3,0) {$J_2$};
        \node at (-3,1.5) {$J_1$};
      \end{tikzpicture}
      \vspace{2mm}
      $N(w)\cap S=\{v_1,v_4\}$.
    \end{minipage}
    \caption{The case of \Cref{3_connected_and_P4} where $|N(w)\cap S| = 2$.}
    \label{two_neigbours}
  \end{figure}

    Observe that if $|V(J_1)|>1$, then at least two vertices of $J_1$ have a neighbor in $S$, since otherwise deleting the unique such vertex would disconnect $G$, contradicting that $G$ is $3$-connected. 
    As the preceding cases exclude one or two neighbors, choose distinct $w_1,w_2\in V(J_1)$ both adjacent to $v_1,v_2,v_4$.
    Let $C$ be the component of $J_1-w_1$ containing $w_2$. Since $J_1$ is connected, $C$ also contains a neighbor of $w_1$.
   This yields an induced minor model of the \Gem with the first four bags $\{w_1\},\{v_2\},\{v_3\},V(J_2)$ with the fifth bag $V(C)\cup\{v_4\}$; see \Cref{three_neigbours}.
    Hence, $J_1$ consists of a single vertex, and by symmetry, so does $J_2$.

  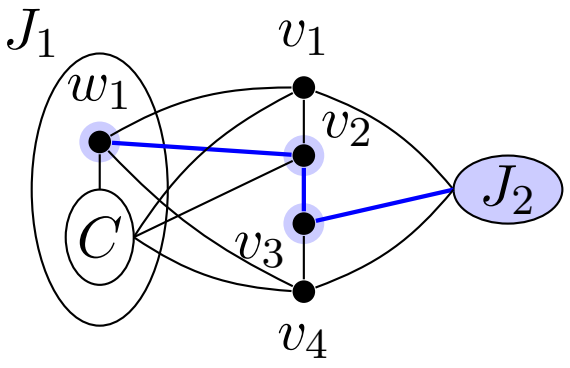
\begin{figure}[htbp]
    \centering
    \begin{tikzpicture}[scale=0.45]
      \begin{scope}[on background layer]
        \fill[blue!20] (0,0.5) circle (0.3);
        \fill[blue!20] (0,-0.5) circle (0.3);
        \fill[blue!20] (-3,0.7) circle (0.3);
      \end{scope}

      \draw[fill=blue!20] (3,0) ellipse (0.8 and 0.5);

      \draw[] (-3,0) ellipse (1 and 2);
        \draw[] (-3,-0.7) ellipse (0.5 and 0.7);

      \node[circle, fill=black, inner sep=1.5pt, label=above:$v_1$] (v1) at (0,1.5) {};
      \node[circle, fill=black, inner sep=1.5pt, label={[label distance=-3pt, yshift=-2pt]5:$v_2$}] (v2) at (0,0.5) {};
      \node[circle, fill=black, inner sep=1.5pt, label={[label distance=-3pt, yshift=2pt]185:$v_3$}] (v3) at (0,-0.5) {};
      \node[circle, fill=black, inner sep=1.5pt, label=below:$v_4$] (v4) at (0,-1.5) {};

      \node[circle, fill=black, inner sep=1.5pt, label=above:$w_1$] (w1) at (-3,0.7) {};

      \draw[] (v1) -- (v2);
      \draw[blue, thick] (v2) -- (v3);
      \draw[] (v3) -- (v4);

      \draw[] (w1) to[bend left=15] (v1);
      \draw[blue, thick] (w1) -- (v2);
      \draw[] (w1) to[bend right=10] (v4);
      \draw[] (-2.5, -0.7) to[bend left=15] (v1);
      \draw[] (-2.5, -0.7) -- (v2);
      \draw[] (-2.5, -0.7) to[bend right=15] (v4);
      \draw[] (w1) -- (-3, -0);

      \draw[] (2.2,0) to[bend right=15] (v1);
      \draw[blue, thick] (2.2,0) -- (v3);
      \draw[] (2.2,0) to[bend left=15] (v4);

      \node at (3,0) {$J_2$};
      \node at (-4,2.3) {$J_1$};
      \node at (-3, -0.7) {$C$};
    \end{tikzpicture}
    \caption{The case of \Cref{3_connected_and_P4} where $|N(w_1)\cap S| = 3$.}
    \label{three_neigbours}
  \end{figure}

    Observe that $G-S$ has exactly two components, both of which are trivial, and each of them is adjacent to both endpoints of $P$ and exactly one vertex of $\{v_2, v_3\}$.
    We thus get that $G$ is isomorphic to the Prism, which concludes the proof.
\end{proof}

Using \Cref{ponomarenko_3_connected,3_connected_and_P4}, we can now prove the main result of this section.

\begin{theorem}\label[theorem]{3_connected_iff}
  Let $G$ be a $3$-connected graph.
  Then $G$ is $\Gem$-induced-minor-free if and only if $G$ is a cograph or $G$ is isomorphic to the Prism.
\end{theorem}
\begin{proof}
  First, assume that $G$ is a $3$-connected $\Gem$-induced-minor-free graph.
  Then, by \Cref{ponomarenko_3_connected}, it follows that either $G$ is a cograph, and the claim is fulfilled, or $G$ has a set $S\subseteq V(G)$ such that $G[S]$ is isomorphic to $P_4$ and every connected component of $G - S$ is a cograph.
  Using \Cref{3_connected_and_P4}, we conclude that $G$ must be isomorphic to the Prism.

  The backward direction follows immediately, since cographs and the Prism are $\Gem$-induced-minor-free graphs.
\end{proof}
 
\subsection{Complete characterization}\label{section:full_charac}

Having proved \Cref{2_connected_iff,3_connected_iff}, we obtain \Cref{full_characterization}, which we restate for convenience.

\gemcharacterization*
\begin{proof}

  Since the \Gem is $2$-connected, \Cref{gem_connnected_components_sufficient} implies that $G$ admits the \Gem as an induced minor if and only if some block $G'$ of $G$ admits the \Gem as an induced minor.

  Fix a block $G'$ of $G$. If $G'$ has at most two vertices, then it is a cograph and is \Gem-induced-minor-free.
  We may therefore assume that $G'$ has at least three vertices, so it is $2$-connected.

  Suppose first that $G'$ is $3$-connected.
  Then \Cref{3_connected_iff} states that $G'$ is $\Gem$-induced-minor-free if and only if it is either a cograph or isomorphic to the Prism.

  Now, suppose that $G'$ is not $3$-connected.
  Since $G'$ is $2$-connected, it has connectivity $2$.
  Then \Cref{2_connected_iff} states that $G'$ is $\Gem$-induced-minor-free if and only if $G'$ admits a simple separator or $G'$ is isomorphic to $K_3$, which is a cograph.
\end{proof}
 
\section{Linear-time recognition algorithm}\label{sec:recognition_algorithm}

In this section, we present \Cref{gem_algo}, a linear-time algorithm for deciding whether a graph $G$ is $\Gem$-induced-minor-free.
It leverages the characterization of $\Gem$-induced-minor-free graphs presented in \Cref{full_characterization}, which enables a simple and efficient decision procedure.

\begin{algorithm}[htbp]
  \caption{A linear-time algorithm to decide if a given graph is $\Gem$-induced-minor-free}\label{gem_algo}
  \KwIn{A graph $G$.}
  \KwOut{``True'' if $G$ is $\Gem$-induced-minor-free; ``False'' otherwise.}

  \ForEach{block $G'$ of $G$}{\nllabel{algoline:for_loop}
    \lIf{$G'$ is a cycle, a cograph, or isomorphic to the Prism}{\Continue}\nllabel{algoline:easy_cases}
    \lIf{$G'$ has no vertex of degree $2$}{\Return{False}}\nllabel{algoline:no_deg_2}
    $P \gets$ a maximal path (possibly a single vertex) of degree-two vertices in $G'$\;\nllabel{algoline:P_path}
    $S \gets N_{G'}(V(P))$\;\nllabel{algoline:u_v_endpoints}
    \lIf{$S$ is not a simple separator of $G'$}{\Return{False}}\nllabel{algoline:not_simple_sep}
  }
  \Return{True\;}\nllabel{algoline:last_return_true}
\end{algorithm}

\algoGem*

\begin{proof}
  We claim that \Cref{gem_algo} decides if a given graph $G$ is $\Gem$-induced-minor-free in time $\mathcal{O}(|V(G)| + |E(G)|)$.
  We first prove its correctness.

  By \Cref{gem_connnected_components_sufficient} and the fact that the \Gem is $2$-connected, we get that the input $G$ admits the \Gem as an induced minor if and only if some block $G'$ contains the \Gem as an induced minor.
  Thus, the loop at \Cref{algoline:for_loop} iterates over all blocks of $G$ and checks whether any of them contains the \Gem as an induced minor.

  We now consider a fixed block $G'$ of $G$.
  Since \Cref{algoline:last_return_true} is reached only if the loop at \Cref{algoline:for_loop} has been completed, it suffices to show that the iteration for $G'$ returns ``False'' if and only if $G'$ contains the \Gem as an induced minor.

  \Cref{algoline:easy_cases} checks whether $G'$ is a cycle, a cograph, or isomorphic to the Prism.
  In each of these cases, $G'$ is indeed \Gem-induced-minor-free, and thus we can skip to the next block, if any.

  Since $K_1$ and $K_2$ are cographs, any block that reaches the next test has at least three vertices and is $2$-connected.
  Then, by \Cref{full_characterization}, $G'$ is $\Gem$-induced-minor-free if and only if $G'$ admits a simple separator $\{u,v\}$.

  We consider two mutually exclusive and exhaustive cases: either $G'$ has a vertex of degree $2$, or it does not.

  If $G'$ has no vertex of degree $2$ but admits a simple separator $\{u,v\}$, then every component of $G'-\{u,v\}$ is thick, and thus $G'$ is a cograph by \Cref{all_uv_neigbour_then_cograph}, which is a contradiction.
  Hence, if $G'$ has no vertex of degree $2$, then it does not admit a simple separator, and thus \Cref{algoline:no_deg_2} correctly returns ``False'' if and only if $G'$ contains the \Gem as an induced minor.

  If $G'$ has a vertex of degree $2$, then \Cref{algoline:P_path,algoline:u_v_endpoints} determine a set $S$ of vertices.
  Recall that $G'$ is not a cycle but is $2$-connected.
  Therefore, by the definition of $P$, the set $S$ is a separator of $G'$ and consists of two vertices $u$ and $v$ of degree greater than $2$ in $G'$.
  If $S$ is a simple separator of $G'$, then \Cref{2_conn_backward} implies that $G'$ is $\Gem$-induced-minor-free.
  Otherwise, the contrapositive of \Cref{gem_im_free_large_degree_sep_simple} implies that $G'$ is not $\Gem$-induced-minor-free.
  Thus, \Cref{algoline:not_simple_sep} correctly returns ``False'' if and only if $G'$ contains the \Gem as an induced minor.

  We now consider the running time of \Cref{gem_algo}.
  Computing the blocks of $G$, which is done at \Cref{algoline:for_loop}, can be performed in time $\mathcal{O}(|V(G)| + |E(G)|)$, as shown by Tarjan~\cite{tarjan_depth-first_1971}.
  For \Cref{algoline:easy_cases}, we can check in linear time whether $G'$ is a cycle or isomorphic to the Prism; checking whether $G'$ is a cograph can also be done in linear time, as shown by Corneil et al.~\cite{corneil_linear_1985}.
  Clearly, \Cref{algoline:no_deg_2} can be performed in linear time.
  For \Cref{algoline:P_path,algoline:u_v_endpoints}, we can start from any vertex of degree $2$ in $G'$ and extend in both directions through vertices of degree $2$ until reaching vertices of degree greater than $2$, which can be done in linear time.
  Finally, \Cref{algoline:not_simple_sep} consists in checking whether the components of $G' - S$ are either thin or thick, which can be performed in linear time, again using Corneil et al.'s algorithm~\cite{corneil_linear_1985} to check whether a component is a cograph.
  Each edge lies in exactly one block, and each block with an edge has at most twice as many vertices as edges.
  The remaining blocks are isolated vertices, so the total size of all blocks is $\mathcal{O}(|V(G)|+|E(G)|)$.
  Overall, we conclude that \Cref{gem_algo} runs in time $\mathcal{O}(|V(G)| + |E(G)|)$.
\end{proof}

\section{Clique-width}\label{section:clique_width}

For each block of a \Gem-induced-minor-free graph, we show how to construct a $4$-expression that leaves a given vertex with a unique label.
This allows us to attach the block at that vertex using a fifth label, eventually showing that the clique-width of a \Gem-induced-minor-free graph is at most~$5$.
We complement this upper bound with a \Gem-induced-minor-free graph of clique-width~$5$, thus showing that the bound is tight.

\begin{lemma}\label{lemma:cograph_labelled_constructions}
  Let $C$ be a cograph and $r\in V(C)$. There is a $3$-expression for $C$ with final label~$1$ on~$r$ and label~$2$ on every other vertex.
\end{lemma}

\begin{proof}
  We proceed by induction on $|V(C)|$. If $C$ consists of $r$ alone, give it label~$1$.
  Otherwise, $C$ is the disjoint union or the join of two nonempty cographs $C_1$ and $C_2$, with $r\in V(C_1)$.
  Construct $C_1$ by induction, keeping $r$ as the unique vertex with label~$1$ and all other vertices with label~$2$.
  Construct $C_2$ separately with labels $2,3$, using the bound of two labels for cographs~\cite{courcelle_linear_2000}, and relabel $2$ to~$3$.
  If $C$ is the join of $C_1$ and $C_2$, join class~$3$ to classes $1$ and~$2$; otherwise, take the disjoint union of $C_1$ and $C_2$.
  Finally, relabel $3$ to~$2$.
\end{proof}

\begin{lemma}\label{lemma:block_four_labels}
  Let $B$ be a block of a \Gem-induced-minor-free graph and $r\in V(B)$.
  Then there is a $4$-expression for $B$ with final label~$1$ on~$r$ and label~$2$ on every other vertex.
\end{lemma}

\begin{proof}
  It suffices to leave $r$ with a unique label. We can then permute the label names throughout the expression so that $r$ has label~$1$, and merge all other labels into~$2$.
By \Cref{full_characterization}, $B$ is a cograph, is isomorphic to the Prism, or has a simple separator.
  The cograph case, including $K_1$ and $K_2$, readily follows from \Cref{lemma:cograph_labelled_constructions}.

  If $B$ is isomorphic to the Prism, denote by $a_1a_2a_3$ and $b_1b_2b_3$ the two triangles of $B$, with matching edges $a_ib_i$ for $i=1,2,3$.
  Construct the $4$-vertex cycle on $a_1,b_1,b_2,a_2$ with distinct labels $1,2,3,4$, respectively. 
    
  Then, relabel $b_2$ to $2$ and $a_2$ to $1$; this leaves $a_1$ and $a_2$ with label~$1$, and $b_1$ and $b_2$ with label~$2$.
  By symmetry, take $r=a_3$.
  Give $a_3$ and $b_3$ the free labels $3$ and~$4$, respectively, join them to each other, and join $a_3$ to class~$1$ and $b_3$ to class~$2$.

  We thus assume that $B$ has a simple separator $S=\{u,v\}$.
  If $r\in S$, we may assume by symmetry that $r=u$, and we set $H=B$.
  Otherwise, let $J$ be the component of $B-S$ containing $r$ and set $H=B-V(J)$; $J$ is added to $H$ in the last step.
  To construct $H$, we build the thin components first, attach their ends to $u$ and $v$, and then add the thick components.
  We count one-vertex components as thick, since they are complete to $S$ by the $2$-connectivity of $B$.
  Each nontrivial, thin component is a path whose only edges to $S$ join one end to $u$ and the other to~$v$.
  Let us describe those steps in detail.

  Order the vertices of each thin component of $H-S$ from the neighbor of $u$ to the neighbor of $v$.
  Begin with the edge on its first two vertices, labeled $3$ and~$2$ in this order.
  We can extend the path one vertex at a time as follows.
  Start by relabeling $1$ to~$4$ and then $2$ to~$1$.
  Create the next vertex of the path with label~$2$ and join label~$2$ vertices to label~$1$ vertices.
  Repeating this until all vertices of the path are created, we obtain a path with ends labeled $3$ and~$2$.
  We further relabel $1$ to~$4$ so that all internal vertices are labeled~$4$.

  Take the disjoint union of the thin components and a new vertex $u$ of label~$1$.
  Note that $u$ is unique in its label.
  Join vertices with label~$1$ to those with label~$3$ to attach $u$ to its neighbor in each thin component.
  Relabel $3$ to~$4$ and create $v$ with the freed label~$3$.
  Join labels $3$ and~$2$ to attach $v$ to the other end of each path.
  Relabel $2$ to~$4$.
  If $uv\in E(B)$, join labels $1$ and~$3$.
  At this point, $u$ has label~$1$, $v$ has label~$3$, and every vertex of a thin component has label~$4$.

  Each thick component of $H-S$ is a cograph, so we can construct it separately with two labels and give all its vertices final label~$2$.
  Take the disjoint union of these components with the graph built so far.
  Since they are complete to $S$, join vertices with label~$2$ to labels~$1$ (of $u$) and~$3$ (of $v$), and then relabel $2$ to~$4$.
  This gives $H$ with $u$ labeled~$1$, $v$ labeled~$3$, and every other vertex labeled~$4$.
If $r=u$, relabel $3$ and $4$ to~$2$ to obtain the required expression.

  It remains to add $J$ when $r\notin S$.
  If $J$ is thick, relabel $1$ to~$3$, so that vertices with label~$3$ consist exactly of $u$ and $v$.
By \Cref{lemma:cograph_labelled_constructions}, construct $J$ separately with $r$ labeled~$1$ and its other vertices labeled~$2$.
  In the disjoint union, join label~$3$ vertices to vertices with labels~$1$ and~$2$.

  If $J$ is thin, construct the path between $u$ and $v$ through $J$ from both endpoints, stopping just before $r$ on each side.
  On either side, let $i$ be the label of the current endpoint, initially $1$ at $u$ and $3$ at $v$.
  To extend this side by one vertex, create it with label~$2$, join $2$ to~$i$, relabel $i$ to~$4$ and then $2$ to~$i$.
  Thus the current end on each side has a unique label.
  When we stop, the two neighbors of $r$ have unique labels $1$ and~$3$, respectively.
  Relabel $1$ to~$3$, create $r$ with label~$1$, and join it to label~$3$ vertices.
  In either case, relabel $3$ and $4$ to~$2$ to finish.
\end{proof}

The clique-width of a graph is at most the maximum of the clique-widths of its blocks plus $2$; see~\cite{boliac2002clique,lozin2004band,bieliński2026cliquewidthinducedtopologicalminors}.
Thus, \Cref{lemma:block_four_labels} implies that \Gem-induced-minor-free graphs have clique-width at most $6$.
In what follows, we improve this bound to $5$ by showing how to attach a block at a cut vertex with a fifth label, and then show that this bound is tight.

\cwFive*

\begin{proof}
  Let $G$ be a \Gem-induced-minor-free graph.
  We assume that $G$ is connected, since the clique-width of a disconnected graph is the maximum of the clique-widths of its components.

  We prove a stronger statement by induction on the number of blocks, namely, that $G$ has a $5$-expression in which label~$5$ may only be used as the target of a relabeling.
  If $G$ has a single block, then we can use \Cref{lemma:block_four_labels}.

  Otherwise, choose a block $B$ containing exactly one cut vertex of $G$, say $r$.
  Then $B-r$ is a component of $G-r$, and $H=G-(V(B)\setminus\{r\})$ is connected with one fewer block.
  By induction, $H$ has a $5$-expression $\Phi$ in which label~$5$ may only be used as the target of a relabeling.
  By permuting the labels $1,2,3,4$ throughout $\Phi$, we may assume that $r$ is created with label~$1$.
  By \Cref{lemma:block_four_labels}, there is a $4$-expression $\Psi$ for $B$ in which $r$ has label~$1$ and all other vertices have label~$2$.
  Relabel vertices with label~$2$ to label~$5$ in $\Psi$, and replace the creation of $r$ in $\Phi$ with the resulting expression using a disjoint union.
  The resulting expression constructs $G$ with label~$5$ used only as a relabeling target.
\end{proof}

We conclude this section by showing that the bound of \Cref{clique_width_5} is tight.

\begin{theorem}\label{theorem:cw_five_lower_bound}
  The graph obtained by attaching a leaf to each vertex of the Prism is \Gem-induced-minor-free and has clique-width~$5$.
\end{theorem}

\begin{proof}
  Let $Q$ be the graph in the statement and let $H$ be the induced subgraph of $Q$ isomorphic to the Prism obtained by deleting the leaves of $Q$.
  The blocks of $Q$ consist of $H$ and six copies of $K_2$, so $Q$ is \Gem-induced-minor-free by \Cref{full_characterization}.

  Denote the two triangles of $H$ by $a_1a_2a_3$ and $b_1b_2b_3$, with matching edges $a_ib_i$ for $i=1,2,3$.
  For each $x\in V(H)$, let $x'$ be the leaf attached to~$x$.

  Suppose we can construct $Q$ with four labels.
  Stop as soon as a labeled graph contains the endpoints of two matching edges and one more vertex adjacent in $Q$ to one of those endpoints.
  Let $G'$ denote the labeled graph at that point.
  Note that those vertices first appear together in the constructed graph at a disjoint union, since neither a join nor a relabeling changes the vertex set.
  Moreover, neither operand of the disjoint union already contains a set of five vertices with this property.
  In particular, no five vertices with this property belong to the same connected component of $G'$.

  \begin{claim}\label{claim:cw_five_vertices}
    At least five vertices of $H$ are present in $G'$, and no two of them from the same triangle have the same label.
  \end{claim}
  \begin{claimproof}
    Suppose that two vertices of the same triangle, say $a_1$ and $a_2$, have the same label in $G'$.
Then the edge $a_1a_2$ belongs to $G'$, as must the edges $a_1b_1$, $a_2b_2$, and $a_1a_1'$, since no later join can distinguish $a_1$ from $a_2$.
    However, these four edges connect $a_1$, $b_1$, $a_2$, $b_2$, and $a_1'$, so all five vertices lie in the same connected component of $G'$, a contradiction.

    Suppose that exactly four vertices of $H$ are present in $G'$.
    The fifth vertex must then be a leaf attached to one of the four endpoints. Without loss of generality, take $a_1$, $a_2$, $b_1$, $b_2$ and $a_1'$ as our five vertices.
    So we can assume that $a_1$ and $a_2$ have distinct labels, and by symmetry, that $b_1$ and $b_2$ also have distinct labels.
    The vertices $a_3$ and $b_3$ distinguish the two triangles in $H$, so all four vertices of $H$ must have distinct labels.
    Besides, each of the four vertices still needs an edge to $a_3$ or $b_3$, neither of which is adjacent to $a_1'$.
    Thus, $a_1'$ would need a fifth label.
  \end{claimproof}

  Call a vertex of $H$ present at the final disjoint union for $G'$ \emph{active} if at least one of its three incident edges in $H$ is still missing from $G'$.
 
  \begin{claim}\label{claim:cw_leaf_label}
    Some leaf $x'$ in $G'$ has a label different from that of every active vertex.
  \end{claim}
  \begin{claimproof}
    By \Cref{claim:cw_five_vertices}, at least five vertices of $H$ are present in $G'$.
    Two of them, say $x$ and $y$, must then share a label.
    No later join between nonempty classes can involve $x'$, since its only neighbor $x$ has the same label as $y$.
    The same holds for $y'$, so both $xx'$ and $yy'$ must already be present in $G'$.
    If an active vertex shared the label of $x'$ in $G'$, the join adding one of its missing edges would also involve $x'$.
    Observe that the label of $x'$ is unavailable to active vertices, leaving at most three labels for them.
  \end{claimproof}

  \begin{claim}\label{claim:cw_six_active_vertices}
    All six vertices of $H$ are present in $G'$ and active at its final disjoint union.
  \end{claim}
  \begin{claimproof}
    We first show that every vertex of $H$ present at the union is active.
    Aiming at a contradiction, suppose that $a_1$ is inactive.
    Then the neighbors of $a_1$ in $H$ are also its neighbors in $G'$.
In particular, at the final disjoint union for $G'$, the operand containing $a_1$ must also contain $a_2$, $a_3$, and $b_1$, since they are all adjacent to $a_1$.
    This operand contains no other vertex of $H$, since any five vertices of $H$ include the endpoints of two matching edges and a fifth vertex adjacent to one of those endpoints.
    By \Cref{claim:cw_five_vertices}, the other operand contains, say, $b_2$.
    In $H$, the vertices $a_2$, $a_3$, and $b_1$ have distinct neighborhoods in $\{b_2,b_3\}$, namely $\{b_2\}$, $\{b_3\}$, and $\{b_2,b_3\}$, respectively.
    None of these edges is present in $G'$.
    This forces three distinct active labels for them.
    But $b_2$ still needs edges to both $a_2$ and $b_1$, so it shares neither of their labels.
    Similarly, $b_2$ cannot have the same label as $a_3$ since $a_3$ is nonadjacent to $b_1$ and they are both active.
    Thus, $a_2,a_3,b_1,b_2$ are active and have four distinct labels in $G'$.
    Together with $x'$, they require five distinct labels, contradicting the assumption that $Q$ can be constructed with four labels.
    Hence, every vertex in $V(H) \cap V(G')$ is active at the final disjoint union for $G'$.

    Recall that at least five vertices of $H$ are present in $G'$.
    From the above argument, we know that all such vertices are active.
    Together, they use at most three labels in $G'$, since $x'$ has a distinct label by \Cref{claim:cw_leaf_label}.
    Also, \Cref{claim:cw_five_vertices} implies that any two such vertices from the same triangle of $H$ have distinct labels.
    If only five vertices of $H$ were present in $G'$, we could take $b_3$ to be the missing vertex of $G'$ in $H$.
    In $H$, it is adjacent to $b_1,b_2$ and to neither $a_1$ nor $a_2$.
    Vertices with the same label in $G'$ must have the same adjacency to $b_3$ in $Q$, so the four vertices $a_1$, $a_2$, $b_1$, and $b_2$ would require four distinct labels in $G'$.
    Together with $x'$, this would require five distinct labels, a contradiction.
    Thus, $G'$ contains all six vertices of $H$.
  \end{claimproof}

  We now conclude the proof.
  Write $\ell_i$ for the label of $a_i$ in $G'$.
  The six vertices of $H$ use at most three labels, and the vertices of each triangle have distinct labels.
  Thus, each of $\ell_1,\ell_2,\ell_3$ occurs exactly once in each triangle.
  By \Cref{claim:cw_six_active_vertices}, $a_1$ is active, so $a_1z$ is missing from $G'$ for some $z\in\{a_2,a_3,b_1\}$.
  The label of $z$ differs from $\ell_1$, since otherwise no later join could add $a_1z$.
  Exchanging indices $2$ and $3$ if necessary, we may assume that $z$ has label~$\ell_2$.
  Since subsequent operations preserve equality of labels, the join that adds $a_1z$ makes every vertex labeled $\ell_1$ in $G'$ adjacent to every vertex labeled $\ell_2$ there.
  Therefore, $b_1$ must be labeled~$\ell_2$, since it is the only neighbor of $a_1$ in the other triangle.
Likewise, $b_2$ has label~$\ell_1$, leaving $a_3$ and $b_3$ with the same label $\ell_3$.
  No later join can add $a_3b_3$, and any other edge of $H$ added at $a_3$ would give $a_3$ and $b_3$ a common neighbor in $H$.
  Since $N_H(a_3)\cap N_H(b_3)=\varnothing$, every edge of $H$ incident with $a_3$ must already be present in $G'$, contrary to the activity of $a_3$.
Hence, $Q$ has clique-width~$5$ by \Cref{clique_width_5}.
\end{proof}
 
\paragraph{AI disclosure.}
GPT-6 found the original proofs that every Gem-induced-minor-free graph has
clique-width at most~$5$ (\Cref{lemma:block_four_labels} and \Cref{clique_width_5}), and that this bound is tight (\Cref{theorem:cw_five_lower_bound}).
The authors simplified and improved those proofs.
The other results in this paper have been obtained without AI assistance.

\bibliography{refs.bib}

\end{document}